\documentclass[11pt, letterpaper,leqno]{amsart}
\usepackage{amssymb}
\usepackage{amsmath}
\usepackage{amsthm}
\usepackage{graphicx}
\usepackage{enumerate}
\usepackage{enumitem}
\usepackage{xcolor}
\usepackage{hyperref}

\numberwithin{equation}{section}

\newtheorem{theo}{Theorem}[section]

\newtheorem{lm}[theo]{Lemma}
\newtheorem{prop}[theo]{Proposition}

\DeclareMathOperator{\D}{\mathbb{D}}

\DeclareMathOperator{\C}{\mathbb{C}}

\DeclareMathOperator{\Ha}{\mathbb{H}}
\DeclareMathOperator{\al}{\alpha}

\theoremstyle{definition}

\newtheorem{rmk}[theo]{Remark}

\title[Semigroups of holomorphic functions]{Semigroups of holomorphic functions; curvature, initial speed, and quasi-geodesic properties of the orbits}
\author[Dimitrios Betsakos]{Dimitrios Betsakos}
\author[Konstantinos Zarvalis]{Konstantinos Zarvalis}
\address{Department of Mathematics, Aristotle University of Thessaloniki, 54124, Thessaloniki, Greece}
\email{betsakos@math.auth.gr}
\address{Department of Mathematics, Aristotle University of Thessaloniki, 54124, Thessaloniki, Greece}
\email{zarkonath@math.auth.gr}


\date{}
\thanks{{\it AI disclaimer}: No AI tools were used in the production of this work.}

\begin{document}

	\begin{abstract}
		We study the hyperbolic curvature of the orbits of a continuous semigroup $(\phi_t)$ of holomorphic functions in the unit disk $\D$. It is shown that the hyperbolic curvature of any of its backward orbits is bounded. This result turns out to imply that the  non-tangential  orbits  are hyperbolic quasi-geodesics. We finally study the initial speed of the orbits including those starting from a boundary point. We provide an explicit upper bound for $|\phi_t(z)-z|, \;z\in \D\cup\partial\D$. 
	\end{abstract}

	\maketitle


\section{{\bf Introduction}}
A function $G$, holomorphic in a simply connected domain $D\subsetneq \C$, is called a \textit{semicomplete vector field} if the Cauchy problem
\begin{equation}\label{i-10}
\begin{cases} w'(t)=G(w(t))
\\
w(0)=z
\end{cases}
\end{equation}
has a solution defined for all $t\geq 0$ and for all $z\in D$. By classical results in the theory of dynamical systems, see e.g \cite[Chapter 2]{Per}, the flow $(\phi_t)$ of a semicomplete vector field is a continuous semigroup of holomorphic self-maps of $D$ (from now on, a \textit{semigroup in} $D$). Namely, $(\phi_t)$ satisfies the following conditions:
\begin{enumerate}
	\item[(i)] $\phi_0(z)=z$, for all $z\in D$,
	\item[(ii)] $\phi_{t+s}(z)=\phi_t\circ\phi_s(z)$, for all $t,s\ge0$ and all $z\in D$,
	\item[(iii)] $\lim\limits_{t\to0^+}\phi_t(z)=z$, for all $z\in D$. 
\end{enumerate}
We will mainly deal with semigroups in the unit disk $\D$. Such semigroups  were introduced by Berkson and Porta \cite{berkson} in 1978.  The field has enjoyed a considerable flourishing recently. A comprehensive overview of the main theory along with the  recent achievements may be found in the monograph \cite{book}.

\medskip

 A classical theorem from \cite{berkson} asserts that, conversely to the above procedure, if $(\phi_t)$ is a semigroup in $\D$, then there exists a unique
 holomorphic, semicomplete vector field $G$ such that $(\phi_t)$ is the flow of the dynamical system (\ref{i-10}). The function $G$ is called {\it the infinitesimal generator} of the semigroup $(\phi_t)$. It follows from the uniqueness of solution of (\ref{i-10}) that each member-function $\phi_t$ of the semigroup is a univalent function. 

\medskip

Let $(\phi_t)$ be a semigroup in $\mathbb D$. 	For a point $z\in\mathbb{D}$, the curve 
	\begin{equation}\label{i2}
	\gamma_z:[0,+\infty)\to\mathbb{D},\;\;\;\; \gamma_z(t)=\phi_t(z),
\end{equation} 	
	 is called the \textit{forward orbit} of $z$. The point $z$ is its \textit{starting point}. In other words,  $\gamma_z$ is an orbit of the dynamical system
	 (\ref{i-10}).  Condition (iii) of the definition of semigroups asserts that $\gamma_z$ is continuous at $0$. This combined with condition (ii) imply that $\gamma_z$ is continuous for every $t\ge0$. It is proved in \cite{berkson} that, in fact, $\gamma_z$ is a real analytic curve and
\begin{equation}\label{i3}
\gamma_z^\prime(t)=G(\gamma_z(t)),\;\;\;\;t\ge0, \;\;z\in\D.
\end{equation}

\medskip

	 By the continuous version of the Denjoy-Wolff Theorem (see \cite[Theorem 5.5.1]{Aba}, \cite[Theorem 8.3.1]{book}), if the semigroup is not a group of hyperbolic rotations, then there exists a unique point $\tau\in\overline{\mathbb{D}}$ such that
	\begin{equation}\label{i4}
	\lim\limits_{t\to+\infty}\phi_t(z)=\lim_{t\to+\infty}\gamma_z(t)=\tau, \quad\text{for all }z\in\mathbb{D}.
	\end{equation} 
		The position of the Denjoy-Wolff point $\tau$ in the closure of the unit disk  leads to a first classification within the class of semigroups:
	\begin{enumerate}
		\item[(1)] if $\tau\in\mathbb{D}$, then $(\phi_t)$ is called \textit{elliptic},
		\item[(2)] if $\tau\in\partial\mathbb{D}$, then $(\phi_t)$ is called \textit{non-elliptic}.
	\end{enumerate}

\medskip

If $z\in\D$, we can also think of a backward orbit of a semigroup starting from $z$ until it reaches a point on the unit circle. More precisely, the function $\phi_t^{-1}$ is defined at $z$ for every $t$ in an interval of the form $[0,T)$.   Let $T_z$ be the supremum of all such numbers $T$.   
	The continuous curve $\tilde\gamma_z:[0,T_z)\to\mathbb{D}$ with
		\begin{equation}\label{i5}
\tilde\gamma_z(t)=\phi_t^{-1}(z)	
\end{equation} 	
is called {\it  the backward orbit} of the semigroup starting from $z$.
We refer to  \cite[Chapter 13]{book} and references therein for the basic properties of backward orbits.

\medskip

Various properties of the orbits have been studied; see e.g. \cite{Bet1}, \cite{BCZ},   \cite{BK}, \cite{BCDG2},   \cite{asympt}, \cite{BCK}, \cite{CZ}, \cite{Gum}, \cite{illinois}. 
In our recent work \cite{BZ}, we have proved that all the orbits of a semigroup are rectifiable curves and the forward orbits are Lipschitz continuous. 
It has also been proved that there exists a  non-elliptic semigroup in $\mathbb D$ such that each one of its forward orbits oscillates as it approaches the Denjoy-Wollf point; see \cite{Bet1}, \cite[Ch. 17]{book}, \cite{CDG}. A similar result holds for backward orbits; see \cite{Kel}. So, it is natural to study the curvature of the orbits. We will use the {\it hyperbolic curvature} since it is conformally invariant. For a curve $\gamma:I\to\mathbb D$ ($I$ is an interval), we denote by ${\rm k_h}(\gamma,t)$ the hyperbolic curvature of $\gamma$ at the point $\gamma(t)$, $t\in I$. Background information about  hyperbolic geometry appears in Sections 2 and 3.

	\medskip
	
Our first result provides bounds for the hyperbolic curvature of the orbits.

	\begin{theo}\label{T1}
	{\rm (a)}	Let $(\phi_t)$ be a non-elliptic semigroup in $\mathbb{D}$. Let $\gamma_z:[0,T_z)\to \mathbb D$, $0<T_z\leq +\infty$,  be a forward or backward orbit (in the former case $T_z=+\infty$) with starting point $z\in\mathbb D$.  Then for every $t\in [0,T_z)$, $|{\rm k_h}(\gamma_z,t)|\leq 4$.\\
		{\rm (b)}	Let $(\phi_t)$ be an elliptic semigroup in $\mathbb{D}$ with Denjoy-Wolff point $\tau$. Let $\tilde\gamma_z:[0,T_z)\to \mathbb D$ be a backward orbit with starting point $z\in\mathbb D\setminus \{\tau\}$.  Then for every $t\in [0,T_z)$, 
		$$
		|{\rm k_h}(\tilde\gamma_z,t)|\leq 4\;\frac{|1-\bar{\tau}z|}{|z-\tau|}+4.
		$$ 
		\end{theo}
	
	Thus,  in the non-elliptic case, we have an absolute bound for both forward and backward orbits. In the elliptic case, we have a bound only for backward orbits and this bound depends on the starting point. We will see later (Remark \ref{T1Rem}) that one cannot expect anything better. 
	
	\medskip
	
  Recall that the hyperbolic curvature of the hyperbolic geodesics in $\mathbb D$ is constant, equal to $0$. Therefore, Theorem \ref{T1} asserts that, in some sense, the orbits of the semigroups are close to be hyperbolic geodesics. There is a related notion appearing in Gromov's hyperbolic geometry, the notion of {\it hyperbolic quasi-geodesic} which we now define. 
 Let  $\Omega\subsetneq\mathbb{C}$ be a simply connected domain and let $\gamma:I\to\Omega$, $I$ an interval,  be a continuous curve. Denote by $d_\Omega(z,w)$ the \textit{hyperbolic distance} of $z,w\in\Omega$ inside $\Omega$ and by $l_\Omega(\gamma;[t_1,t_2])$, $t_1,t_2\in I$, $t_1\le t_2$, the \textit{hyperbolic length} inside $\Omega$ of $\gamma$ between its points $\gamma(t_1)$ and $\gamma(t_2)$. The curve $\gamma$ is called a \textit{hyperbolic quasi-geodesic} (inside $\Omega$) if there exist two constants $A\ge1$ and $B\ge0$ such that
	$$l_\Omega(\gamma;[t_1,t_2])\le A\cdot d_\Omega(\gamma(t_1),\gamma(t_2))+B, \quad\text{for all } \;t_1,t_2\in I,\;\;t_1\le t_2.$$
	So, a quasi-geodesic is a curve that keeps length and distance comparable. Various properties of quasi-geodesics in a general context can be found in \cite{gromov}; see also \cite{book}. 
This notion was studied in connection with semigroups for the first time in \cite{asympt}. It was proven there \cite[Theorem 1.2]{asympt} that if a forward orbit of a non-elliptic semigroup approaches the unit circle non-tangentially, then it is a hyperbolic quasi-geodesic.
Under a certain additional regularity assumption, this result was extended to non-tangential backward orbits in \cite{illinois}.
It was conjectured in \cite[Remark 3.1]{illinois} that this regularity assumption is not necessary.  	
	Using Theorem \ref{T1}, we will prove that conjecture:
	\begin{theo}\label{T2}
		Let $(\phi_t)$ be a semigroup in $\mathbb{D}$ with Denjoy-Wolff point $\tau\in\overline\D$. Let $z\in \D\setminus\{\tau\}$ and let $\tilde\gamma_z:[0,T_z)\to\mathbb{D}$, $0<T_z\leq +\infty$,  be the backward orbit of $(\phi_t)$ that starts from $z$. Then $\tilde\gamma_z$ is a hyperbolic quasi-geodesic inside $\D$ if and only if it converges non-tangentially to a point of the unit circle.		
	\end{theo}

The proof of Theorem \ref{T2} is in Section 4, where we prove also a consequence of Theorem \ref{T2}. One can define the {\it full orbit} of a point $z\in \D$ by taking the ``union" of the forward orbit $\gamma_z$ and the backward orbit $\tilde\gamma_z$; the precise definition is in Section 2. Then we will prove (see Proposition \ref{T2P} in Section 4) that for non-elliptic semigroups, if the full orbit approaches the unit circle non-tangentially in both directions, then it is a hyperbolic quasi-geodesic.

\medskip

We now turn to another property of the orbits. We first remark that the forward orbits can start from a boundary point of $\D$. This is justified as follows. Let $(\phi_t)$ be a semigroup in $\D$. Each function $\phi_t$, as a bounded holomorphic function, has finite non-tangential limit at almost every boundary point. It was proved in \cite{CDP}, \cite{Gum} that
for every $t\geq 0$, the function $\phi_t$ has finite non-tangential limit at {\it every} point $\sigma\in\partial\D$; we denote by $\phi_t(\sigma)$ this non-tangential limit. Gumenyuk \cite{Gum} proved that for every $z\in\overline{\D}$, the function $[0,+\infty)\ni t\mapsto \phi_t(z)$ is continuous. Therefore, one can define the forward orbit $\gamma_z$ for any point $z\in 
\overline{\D}$ by the usual formula $\gamma_z(t)=\phi_t(z), t\in [0,+\infty)$. 

\medskip	

The rate of convergence of a semigroup $(\phi_t)$ towards its Denjoy-Wolff point $\tau$ has been extensively studied and various estimates for the distance $|\gamma_z(t)-\tau|$ (for large $t$) have been proved; see \cite[Chapter 16]{book} and references therein. Very recently, M. D. Contreras, C. Gómez-Cabello, L. Rodr\'iguez-Piazza \cite{CGR} studied the \textit{initial speed} of the forward orbits. They obtained the sharp inequality
	\begin{equation}\label{i15}
|\gamma_z(t)-\gamma_z(0)|=|\phi_t(z)-z|\leq C\sqrt{t},\;\;\;t>0,\;\;z\in\D,
\end{equation} 
where $C$ is a constant that depends on the semigroup but it is independent of $z$ and $t$. In Section 5,  we make the dependence of the constant $C$ on the semigroup explicit, simple, and natural. 

\begin{theo}\label{T3}
	{\rm (a)} Let $(\phi_t)$ be a non-elliptic semigroup in $\D$ with infinitesimal generator $G$. For every $t\ge0$ and every $z\in	\overline{\D}$,
\begin{equation}\label{T3e1}
|\gamma_z(t)-z|\leq 16 \sqrt{|G(0)|}\;\sqrt{t}.
\end{equation} 
{\rm (b)}
Let $(\phi_t)$ be an elliptic semigroup in $\D$ with infinitesimal generator $G$ and Denjoy-Wolff point $\tau$. For every $t\ge0$ and every $z\in	\overline{\D}$,
\begin{equation}\label{T3e2}
|\gamma_z(t)-z|\le \frac{16\sqrt{10}}{1-|\tau|}\;\sqrt{|G'(\tau)|}\;\sqrt{t}.
\end{equation} 	
	\end{theo}
See Remarks \ref{T3Rem2} and \ref{T3Rem3} for some comments regarding the constants in
(\ref{T3e1}) and (\ref{T3e2}).


\section{{\bf Preliminaries}}

\subsection{Hyperbolic Geometry}
Having already hinted at the notions of hyperbolic distance and hyperbolic length, we provide here some more information about hyperbolic geometry. The interested reader may refer to \cite[Chapter 1]{Aba},  \cite[Chapter 5]{book} and references therein.

The \textit{hyperbolic metric} of the unit disk $\mathbb{D}$ is given by
$$\lambda_\mathbb{D}(z)|dz|=\frac{|dz|}{1-|z|^2}, \quad z\in\mathbb{D}.$$
The function $\lambda_\mathbb{D}$ is called the \textit{hyperbolic density} of $\mathbb{D}$. Both the definitions transcend in the setting of an arbitrary simply connected domain $\Omega\subsetneq\mathbb{C}$. In fact, if $f:\Omega\to\mathbb{D}$ is a Riemann mapping, then the hyperbolic density of $\Omega$ may be given through the formula
$$\lambda_\Omega(z)=\lambda_\mathbb{D}(f(z))|f'(z)|, \quad z\in\Omega.$$
It can be proved that the definition of $\lambda_\Omega$ is independent of the choice of the Riemann map $f$. Let $\gamma:[0,+\infty)\to\Omega$ be a piecewise smooth curve. Then, for $t_2\ge t_1\ge0$, the hyperbolic length of $\gamma$ between the points $\gamma(t_1), \gamma(t_2)$ is computed through the formula
$$l_\Omega(\gamma;[t_1,t_2])=\int\limits_{\gamma}\lambda_\Omega(z)|dz|=\int\limits_{t_1}^{t_2}\lambda_\Omega(\gamma(t))|\gamma'(t)|dt.$$
 The hyperbolic distance inside $\Omega$ between two points  $z,w\in\Omega$ is
$$d_\Omega(z,w)=\inf\limits_{\delta}l_\Omega(\delta;[0,1]),$$
where the infimum is taken over all piecewise smooth curves $\delta:[0,1]\to\Omega$ satisfying $\delta(0)=z$ and $\delta(1)=w$. In fact, for any choice of $z,w\in\Omega$, the infimum is attained for a unique curve which is called a hyperbolic \textit{geodesic}. Furthermore, the hyperbolic distance satisfies the triangle inequality, while also possessing a useful monotonicity property. For two simply connected domains $\Omega_1\subseteq\Omega_2\subsetneq\mathbb{C}$ and for $z,w\in\Omega_1$, 
$$
d_{\Omega_1}(z,w)\ge d_{\Omega_2}(z,w).
$$
We will also need an inequality of B. Osgood \cite[Theorem 3]{osgood}: 
\begin{equation}\label{osgoodI}
 |\nabla\log \lambda_\Omega(w)|\leq 4\;\lambda_\Omega(w)\;,\;\;w\in \Omega, 
\end{equation}
which holds for every simply connected domain $\Omega\subsetneq\mathbb{C}$.

\medskip

To end the subsection, we make a quick mention to the hyperbolic geometry of a horizontal strip. During the course of certain proofs, it will be deemed convenient to exploit the conformal invariance of the hyperbolic quantities and to use a conformal mapping onto the horizontal strip $S:=\{z\in\mathbb{C}:|\text{Im}z|<\frac{\pi}{2}\}$. By proceeding to this change of setting, our work is facilitated because of the simple form of $\lambda_S$, the hyperbolic metric in $S$. Indeed, for $z\in S$, we have
$$\lambda_S(z)=\frac{1}{\cos(\text{Im}z)}.$$
Moreover, the real line is the trace of a hyperbolic geodesic of $S$ since it is an axis of symmetry. The same is true for any vertical line segment with endpoints on $\partial S$.

\medskip

\subsection{Additional Information on Semigroups}\label{2.2}
An important tool in the study of a semigroup is its \textit{Koenigs function} (see \cite[Chapter 5]{Aba}, \cite[Chapter 9]{book}). The definition of this function depends on the type (elliptic or non-elliptic) of the semigroup.
If $(\phi_t)$ is an elliptic semigroup in $\mathbb{D}$ with Denjoy-Wolff point $\tau\in\mathbb{D}$, then there exists a complex number $\mu$ with $\text{Re}\mu>0$ such that
$$
\phi_t'(\tau)=e^{-\mu t}, \quad\text{for all }t\ge0.
$$
This number is called the \textit{spectral value} of the semigroup. We define the Koenigs function of $(\phi_t)$ as the (unique up to a multiplicative complex constant) conformal mapping $h:\mathbb{D}\to\mathbb{C}$ such that $h(\tau)=0$ and
$$
h(\phi_t(z))=e^{-\mu t}h(z),\quad\text{for all }t\ge0\text{ and }z\in\mathbb{D}.
$$ 
If $(\phi_t)$ is a non-elliptic semigroup in $\mathbb{D}$, then its Koenigs function is the (unique up to an additive complex constant) conformal mapping $h:\mathbb{D}\to\mathbb{C}$ such that 
$$
h(\phi_t(z))=h(z)+t, \quad\text{for all }t\ge0\text{ and }z\in\mathbb{D}.
$$ 
In both cases, the simply connected domain $\Omega:=h(\mathbb{D})$ is called the \textit{Koenigs domain} of the semigroup. When $(\phi_t)$ is elliptic, the Koenigs domain is \textit{$\mu$-spirallike}; this means that $e^{-\mu t}\Omega\subseteq\Omega$, for all $t\ge0$. Moreover, given $z\in\mathbb{D}$, the image of its forward orbit is the half-spiral $\{e^{-\mu t}h(z):t\ge0\}$. For non-elliptic semigroups, $\Omega$ is \textit{convex in the positive direction} (also known as \textit{starlike at infinity}); this means that $\Omega+t\subseteq\Omega$, for all $t\ge0$. 
The image of the forward orbit $\gamma_z$ through $h$ is the horizontal half-line $\{h(z)+t:t\ge0\}$. 

\medskip

The domains that are convex in the positive direction have some interesting hyperbolic geometric properties; we will need them in Section 4.

\begin{lm}\label{L3points}
Let $\Omega\subsetneq \mathbb C$ be a domain convex in the positive direction.\\
{\rm (a)}  If $\zeta_1,\zeta_2\in\Omega$, ${\rm Im}\,\zeta_1={\rm Im}\,\zeta_2$, and ${\rm Re}\,\zeta_1<{\rm Re}\,\zeta_2$, then $\lambda_\Omega(\zeta_1)\ge\lambda_\Omega(\zeta_2)$.\\
{\rm (b)} 	If $w_1, w_2, w_3\in\Omega$, ${\rm Im}\,w_1={\rm Im}\,w_2={\rm Im}\,w_3$, and ${\rm Re}\,w_1<{\rm Re}\,w_2<{\rm Re}\,w_3$, then $d_\Omega(w_2,w_3)\leq d_\Omega(w_1,w_3)$.
\end{lm}
\begin{proof}
(a) The inequality $\lambda_\Omega(\zeta_1)\ge\lambda_\Omega(\zeta_2)$ is an immediate consequence of Minda's reflection principle for the hyperbolic metric; see \cite{M}. 

\medskip

(b) Let $\delta:[0,1]\to \Omega$ be the hyperbolic geodesic of $\Omega$ with $\delta(0)=w_3$ and $\delta(1)=w_1$. There exists a $t_o\in (0,1)$ such that ${\rm Re}\,\delta(t_o)={\rm Re}\,w_2$. Set $w_2'=\delta(t_o)$. Consider the curve (vertical segment) $\gamma:[0,1]\to\mathbb C$, $\gamma(t)=(1-t) w_2'+tw_2$, and note that, by the convexity property of $\Omega$, $\gamma$ lies in $\Omega$. A straightforward application of (a), shows that
$$
l_\Omega(\gamma;[0,1])\leq l_\Omega(\delta;[t_o,1]).
$$
Hence
\begin{eqnarray}\label{L3pointsp5}
d_\Omega(w_1,w_3)&=&l_\Omega(\delta;[0,1])=l_\Omega(\delta;[0,t_o])+l_\Omega(\delta;[t_o,1]) \\
&\geq & l_\Omega(\delta;[0,t_o])+l_\Omega(\gamma;[0,1])\geq d_\Omega(w_2,w_3). \nonumber
\end{eqnarray}
\end{proof}




\medskip

 Let $(\phi_t)$ be a semigroup in $\mathbb{D}$. Then, as we mentioned in the Introduction, there exists a unique holomorphic mapping, the infinitesimal generator of $(\phi_t)$,  $G:\mathbb{D}\to\mathbb{C}$ such that
$$
\frac{\partial\phi_t(z)}{\partial t}=G(\phi_t(z)), \quad\text{for all }t\ge0\text{ and all }z\in\mathbb{D}.
$$
There exists a useful relation between the Koenigs function and the infinitesimal generator. Indeed (see \cite[Theorem 10.1.4 and Corollary 10.1.12]{book}), for an elliptic semigroup with spectral value $\mu$ and Denjoy-Wolff point $\tau$,
\begin{equation}\label{hG elliptic}
G(z)=-\mu\frac{h(z)}{h'(z)},\;\;\;z\in\D,\;\;\;\hbox{and}\;\;\;G'(\tau)=-\mu.
\end{equation}
For a non-elliptic semigroup,
\begin{equation}\label{hG nonelliptic}
G(z)=\frac{1}{h'(z)},\;\;\;z\in\D. 
\end{equation}

\medskip

For $z\in\mathbb{D}$, the ``union'' $\hat{\gamma}_z$ of the backward orbit $\tilde{\gamma}_z:[0,T_z)\to\mathbb{D}$ together with the forward orbit $\gamma_z$ form the \textit{full orbit} of $z$ (also known as a \textit{maximal invariant curve} in literature). More formally, the full orbit of $z$ is the curve $\hat{\gamma}_z:(-T_z,+\infty)\to\mathbb{D}$, with 
$$
\hat{\gamma}_z(t)=\begin{cases} \tilde{\gamma}_z(-t),\;\;\; t\in(-T_z,0],\\ \gamma_z(t), \;\;\;\;\;\;t\in[0,+\infty).
\end{cases}
$$
 When we have an elliptic semigroup $(\phi_t)$ and take $z=\tau$, then $\hat{\gamma}_z(t)=\tau$, for all $t\in\mathbb{R}$. In any other case, the full orbit of $z$ is not constant.
 
 \medskip
 
 We proceed to a construction that is just a reformulation of \cite[Theorem 1.1]{BK} in the setting of the horizontal strip $S=\{z\in\mathbb{C}:|\text{Im}z|<\frac{\pi}{2}\}$. Given a non-elliptic semigroup $(\phi_t)$ with Denjoy-Wolff point $\tau$, let  $\pi(\phi_t(0))$ be the hyperbolic projection of $\phi_t(0)$ onto the diameter with endpoints $\pm\tau$,
 In the aforementioned article, the authors prove that the quantity $d_\mathbb{D}(0,\pi(\phi_t(0)))$ is a strictly increasing function of $t\ge0$; a result conjectured in \cite{BCK}.
 Speaking in terms of the geometry of the unit disk, this monotonicity signifies the following observation: let $\Gamma_t$ be the hyperbolic geodesic in $\mathbb{D}$ which is perpedincular to the diameter $(-\tau,\tau)$ and passes through $\phi_t(0)$. Denote by $R_t$ the connected component of $\mathbb{D}\setminus\Gamma_t$ which contains $\tau$ on its boundary. The above monotonicity implies that the sub-orbit $\{\phi_s(0):s>t\}$ lies inside $R_t$.
 
\begin{figure}
 	\centering
 	\includegraphics[scale=0.44]{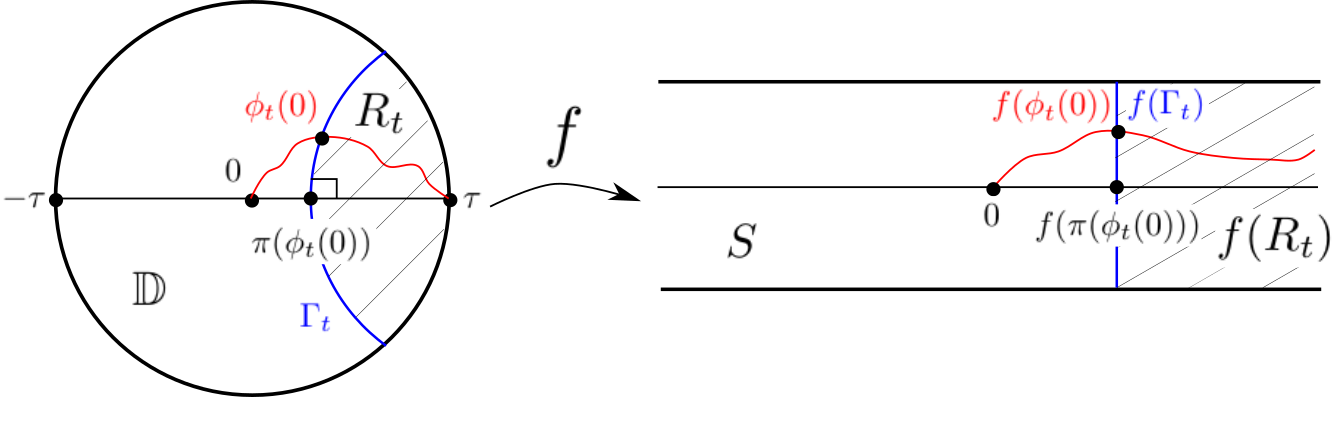}
 	\caption{The construction of the set $R_t$ and its image.}
 	\label{kara}
 \end{figure}

 Now, consider a Riemann mapping $f:\mathbb{D}\to S$ that maps $\tau$ to the prime end of $\infty$ defined by crosscuts with real parts that increase to $+\infty$ and $-\tau$ to the remaining prime end of $\infty$. The corresponding diameter is mapped onto the real line and every geodesic $\Gamma_t$ is mapped onto a vertical segment with endpoints on the boundary of $S$. We easily understand that each domain $R_t$ is mapped onto a horizontal semi-strip. As a result, the monotonicity of $d_\mathbb{D}(0,\pi(\phi_t(0)))$ means that the curve $f\circ\gamma_0$ (i.e. the image through $f$ of the orbit starting from $0$) has strictly increasing real part (see Figure \ref{kara}). 
 
 Using an automorphism of the unit disc that maps $0$ to some $z\in\mathbb{D}$ and fixes $\tau$, we may map the diameter $(-\tau,\tau)$ onto a hyperbolic geodesic $\eta$ of $\mathbb{D}$ that passes through $z$ and has $\tau$ as an endpoint. By the conformal invariance of the hyperbolic distance, the hyperbolic projection $\pi(\phi_t(0))$ is mapped onto the point of $\eta$ that is closest to $z$, speaking in hyperbolic terms. We may map $\mathbb{D}$ conformally onto $S$ sending $\eta$ onto the real line and $\tau$ to the prime end of $S$ corresponding to $\infty$ and defined by crosscuts with increasing real parts. The monotonicity of the initial quantity $d_\mathbb{D}(0,\pi(\phi_t(0)))$ signifies that the image of the forward orbit $\gamma_z$ inside $S$ has strictly increasing real part.

 Finally, if we have a backward orbit $\tilde\gamma_z:[0,T_z)\to\mathbb{D}$ of $(\phi_t)$ that converges to $\sigma\in\partial\mathbb{D}$, then we may once again proceed to a similar construction through an automorphism of the unit disk that maps $0$ and $\tau$ to $z$ and $\sigma$, respectively. This time, we move to $S$ by sending $\sigma$ to the prime end of $S$ corresponding to $\infty$ and defined by crosscuts with decreasing real parts. Therefore, every such backward orbit may be mapped onto a curve contained inside $S$, that has strictly decreasing real part.


\subsection{Harmonic Measure}

We are in need of one more conformally invariant quantity, the \textit{harmonic measure}. Let $\Omega\subset\mathbb{C}$ be a simply connected domain with non-polar boundary and let $E$ be a Borel subset of $\partial\Omega$. The harmonic measure of $E$ with respect to $\mathbb{D}$ is the solution of the generalized Dirichlet problem for the Laplacian in $\Omega$ with boundary function $\chi_E$. For $z\in\Omega$, we are going to use the notation $\omega(z,E,\Omega)$ for the harmonic measure of $E$ with respect to $\Omega$. For $z\in E$, we set $\omega(z,E,\Omega)=1$. For a more detailed account of harmonic measure,  the interested reader may refer to \cite[Chapter 7]{book}, \cite{Garnett}.

There are several properties of harmonic measure that will be of use in the upcoming sections. First of all, the harmonic measure is a conformal invariant. Moreover, it satisfies the following monotonicity property: if $\Omega_1\subseteq\Omega_2$ are two simply connected domains with non-polar boundaries, $E\subset\partial\Omega_1\cap\partial\Omega_2$ is Borel and $z\in\Omega_1$, then $\omega(z,E,\Omega_1)\le\omega(z,E,\Omega_2)$. In addition, the harmonic measure is a Borel probability measure on $\partial\Omega$ and as such it is bounded below by $0$ and above by $1$.

Other than the basic properties described above, we are going to need certain more involved results and estimates concerning the harmonic measure. We commence with a result connecting the harmonic measure of a continuum to its diameter.

\begin{lm}[\cite{FRW},\cite{Solynin}]\label{solynin}
	Let $E\subset\overline{\mathbb{D}}\setminus\{0\}$ be a continuum and set $d=\textup{diam}E$. Denote by $D$ the connected component of $\mathbb{D}\setminus E$ that contains $0$. Let $E_d$ be an arc on $\partial\mathbb{D}$ satisfying $\textup{diam}E_d=d$ (in the extremal case when $d=2$, we take $E_d$ to be a half-circle). Then
	\begin{equation}
		\omega(0,E,D)\ge\omega(0,E_d,\mathbb{D}).
	\end{equation}
\end{lm}


To end the subsection, we mention one more useful result, a direct corollary of the Beurling-Nevanlinna projection theorem; see e.g. \cite[Chapter III, Corollary 9.3]{Garnett}

\begin{lm}\label{disk-lemma}
	Let $\Omega\subsetneq\mathbb{C}$ be a simply connected domain, $z\in\Omega$ and $\zeta\in\partial\Omega$. Then for  $0<r<|z-\zeta|$,
	\begin{equation}
		\omega(z,D(\zeta,r)\cap\partial\Omega,\Omega)\le\frac{4}{\pi}\frac{1}{\sqrt{{\rm dist}(z,\partial\Omega)}}\;\sqrt{r},
	\end{equation}
	where $D(\zeta,r)$ denotes the Euclidean disk of center $\zeta$ and radius $r$.
\end{lm}


\section{{\bf Curvature of the orbits}}

In this section, we will prove Theorem \ref{T1}. We first 
provide some information with regard to the Euclidean and  hyperbolic  curvatures. We mostly follow \cite{curv}.

\medskip

For a smooth curve $\gamma:I \to\mathbb{C}$, where $I\subset\mathbb{R}$ is an interval, the Euclidean curvature of $\gamma$ at its point $\gamma(t_0)$, $t_0\in I$, is denoted by ${\rm k}(\gamma,t_0)$.
Let $\theta(t_0)$ be the angle formed between the tangent vector at $\gamma(t_0)$ and the positive horizontal semi-axis. It follows from the definition of curvature that
\begin{equation}\label{cur1}
{\rm k}(\gamma,t_0)=\lim\limits_{t\to t_0^-}\frac{\theta(t_0)-\theta(t)}{L(\gamma;[t,t_0])}=\lim\limits_{t\to t_0^+}\frac{\theta(t)-\theta(t_0)}{L(\gamma;[t_0,t])},
\end{equation}
where 
 $L(\gamma;[a,b])$ denotes the Euclidean length of a curve $\gamma$ between its two points $\gamma(a),\gamma(b)$.

\medskip

The hyperbolic curvature of a curve lying in a simply connected domain $\Omega\subsetneq\mathbb C$ is the geodesic curvature for $\Omega$ equipped with the hyperbolic metric $\lambda_\Omega$. We refer to \cite{GF}, \cite{curv} for more information.  
The hyperbolic curvature may be computed through its relation with Euclidean curvature:
\begin{equation}\label{relation}
{\rm k}(\gamma,t_0)=\lambda_\Omega(\gamma(t_0)){\rm k_h}(\gamma,t_0)+\frac{\partial}{\partial n }\log\lambda_\Omega(\gamma(t_0)),
\end{equation}
where $\frac{\partial}{\partial n }$ denotes the normal (to $\gamma$) derivative.
 Hyperbolic curvature is conformally invariant. So, if $\gamma:I\to\mathbb{C}$ is a smooth curve and $f$ a conformal mapping with $\gamma(I)$ in its domain, then ${\rm k_h}(f\circ\gamma,t)={\rm k_h}(\gamma,t)$, for all $t\in I$.
 
\medskip

We now prove Theorem \ref{T1} which we restate here:
	\begin{theo}\label{T1r}
	{\rm (a)}	Let $(\phi_t)$ be a non-elliptic semigroup in $\mathbb{D}$. Let $\gamma_z:[0,T_z)\to \mathbb D$, $0<T_z\leq +\infty$,  be a forward or backward orbit (in the former case $T_z=+\infty$) with starting point $z\in\mathbb D$.  Then for every $t\in [0,T_z)$, $|{\rm k_h}(\gamma_z,t)|\leq 4$.\\
{\rm (b)}	Let $(\phi_t)$ be an elliptic semigroup in $\mathbb{D}$ with point $\tau$. Let $\tilde\gamma_z:[0,T_z)\to \mathbb D$ be a backward orbit with starting point $z\in\mathbb D\setminus \{\tau\}$.  Then for every $t\in [0,T_z)$, 
$$
|{\rm k_h}(\tilde\gamma_z,t)|\leq 4\;\frac{|1-\bar{\tau}z|}{|z-\tau|}+4.
$$ 		
\end{theo}
\begin{proof}
(a)  Let $h$ be the Koenigs function of the semigroup. Then $h\circ \gamma_z([0,T_z))$ is a half-line (or a rectilinear segment) in $\Omega=h(\D)$. So, by Osgood's inequality (\ref{osgoodI}) and (\ref{relation}) (see \cite{GF}), 
\begin{equation}\label{T1p1}
|{\rm k_h}(h\circ\gamma_z,t)|\leq 4,\;\;\;\;\;\;t\in [0,T_z).
\end{equation}
By the conformal invariance of the hyperbolic curvature,
\begin{equation}\label{T1p2}
|{\rm k_h}(\gamma_z,t)|\leq 4,\;\;\;\;\;\;t\in [0,T_z).
\end{equation}

\medskip

(b)  Let $\mu$ be the spectral value of the semigroup and $h$ its Koenigs function.
We assume first that $\tau=0$.
Set $\theta_\mu=\arg\mu \in (-\frac{\pi}{2},\frac{\pi}{2})$. The Koenigs domain $\Omega=h(\D)$ satisfies  $e^{-\mu t}\Omega\subset  \Omega$; it is a spirallike domain.
Let $\tilde\gamma_z:[0,T_z)\to \mathbb D$ be a  backward orbit with starting point $z\in\mathbb D$. Then $h\circ \tilde\gamma_z$ is a spiral curve with equation 
\begin{equation}\label{T1p3}
h\circ \tilde\gamma_z(t)=h(z)\;e^{t|\mu|e^{i\theta_\mu}}, \;\;\;\;\;\;t\in [0,T_z).
\end{equation}
If $\theta_\mu=0$, then $\Omega$ is a starlike domain and $h(\tilde\gamma_z)$ is a half-line (or rectilinear segment). Thus, as in part (a) of this proof, 
$|{\rm k_h}(\tilde\gamma_z,t)|\leq 4$ for every $t\in [0,T_z)$. So, we assume 
$\theta_\mu\neq 0$.  
By a straightforward calculation, the Euclidean curvature of $h\circ \tilde\gamma_z$ is given by
\begin{equation}\label{T1p4}
|{\rm k}(h\circ \tilde\gamma_z,t)|=\frac{1}{|h(z)|e^{t|\mu|\cos\theta_ \mu}\sqrt{1+\cot^2\theta_\mu}}, \;\;\;\;t\in [0,T_z). 
\end{equation}
Therefore, by (\ref{relation}), for $t\in [0,T_z)$,
\begin{equation}\label{T1p5}
|{\rm k_h}(h\circ\tilde\gamma_z,t)|\leq \frac{\left(|h(z)|e^{t|\mu|\cos\theta_ \mu}\sqrt{1+\cot^2\theta_\mu}\right)^{-1}+ |\nabla\log \lambda_\Omega(h\circ\tilde\gamma_z(t))|}{\lambda_\Omega(h\circ\tilde\gamma_z(t))}  .
\end{equation}
Now we use the trivial inequality
\begin{equation}\label{T1p6}
\sqrt{1+\cot^2\theta_\mu}\geq 1,
\end{equation}
Osgood's inequality (\ref{osgoodI}), and the inequalities
\begin{equation}\label{T1p7}
\lambda_\Omega(h\circ\tilde\gamma_z(t))=\lambda_\Omega(e^{\mu t}h(z))=|e^{-\mu t}|\lambda_{e^{-\mu t}\Omega}(h(z))\geq |e^{-\mu t}|\lambda_\Omega (h(z)),
\end{equation}
which come from the conformal invariance and the domain monotonicity of the hyperbolic metric.

Using these inequalities, we see that (\ref{T1p5}) implies that
\begin{equation}\label{T1p9}
|{\rm k_h}(h\circ\tilde\gamma_z,t)|\leq \frac{1}{\lambda_\Omega(h(z))|h(z)|}+4.
\end{equation}
By a classical estimate for univalent functions (see \cite[Theorem 1.6]{pomm}),
\begin{equation}\label{T1p10}
\frac{1}{\lambda_\Omega(h(z))|h(z)|}=(1-|z|^2)\frac{|h^\prime(z)|}{|h(z)|}\leq 
(1-|z|^2)\frac{1+|z|}{|z|(1-|z|)}\leq \frac{4}{|z|}.
\end{equation}
Hence (\ref{T1p9}) gives 
\begin{equation}\label{T1p11}
|{\rm k_h}(h\circ\tilde\gamma_z,t)|\leq \frac{4}{|z|}+4.
\end{equation}

\medskip

Finally, we remove the assumption $\tau=0$. Suppose that $\tau\in\D\setminus \{0\}$. Set
$$
\psi(\zeta)=\frac{\tau-\zeta}{1-\bar{\tau}\zeta}.
$$
The semigroup $(\psi\circ\phi_t\circ \psi^{-1})$ has Denjoy-Wolff point $0$ and $\psi\circ \tilde\gamma_z$ is a backward orbit of this new semigroup starting from the point $\psi(z)$. By what we have proved above,
\begin{equation}\label{T1p15}
|{\rm k_h}(\tilde\gamma_z,t)|=|{\rm k_h}(\psi\circ\tilde\gamma_z,t)|\leq
\frac{4}{|\psi(z)|}+4
= 4\;\frac{|1-\bar{\tau}z|}{|z-\tau|}+4.
\end{equation}

\end{proof}


\section{{\bf Quasi-geodesics}}

In this section, we will prove Theorem \ref{T2}. 
First, we present a rather trivial lemma about the Euclidean length of a curve bounded by a rectangle. Recall that we denote by $L(\gamma;[t_1,t_2])$ the Euclidean length of some curve $\gamma:[a,b]\to\mathbb{C}$ between its points $\gamma(t_1)$ and $\gamma(t_2)$, where $a\le t_1\le t_2\le b$.

\begin{lm}\label{rect}
	Let $R\subset\mathbb{C}$ be a rectangle with vertices $0,a,ib,a+ib$, where $a,b>0$. Suppose that $\gamma:[0,1]\to \overline{R}$ is a piecewise smooth curve with increasing real and imaginary parts, such that $\gamma(0)=0$ and $\gamma(1)=a+ib$. Then, $L(\gamma;[0,1])\le a+b$.
\end{lm}
\begin{proof}
	By the hypothesis, we are allowed to write $\gamma(t)=at+ig(t)$, $t\in[0,1]$, where $g$ is a real, piecewise differentiable, increasing function (and thus $g'(t)\ge0$) satisfying $g(0)=0$ and $g(1)=b$. Then
	\begin{eqnarray*}
		L(\gamma;[0,1])&=&\int\limits_{0}^{1}|\gamma'(t)|dt=
		\int\limits_{0}^{1}\sqrt{a^2+(g'(t))^2}dt
		\le\int\limits_{0}^{1}(a+|g'(t)|)dt\\
		&=&a\int\limits_{0}^{1}dt+\int\limits_{0}^{1}g'(t)dt
		=a+b.
	\end{eqnarray*}
\end{proof}

We are in need of one more lemma before we move on to our main result with regard to quasi-geodesics. 

\begin{lm}\label{righttriangle}
	Consider a horizontal strip $S$ and let $\gamma:[0,+\infty)\to S$ be an analytic curve such that:
	\begin{enumerate}
		\item[\textup{(i)}] $\gamma(t)=-t+ig(t)$, for some non-constant real analytic function $g$,
		\item[\textup{(ii)}] $|{\rm k}(\gamma,t)|\le c$, for all $t\ge0$, for some positive constant $c$.
	\end{enumerate}
	There exists a positive constant $\Lambda$ such that if $y>x\ge0$ are two successive positions of local extrema  of $g$, then $L(\gamma;[x,y])\le\Lambda(y-x)$.
\end{lm}
\begin{figure}
	\centering
	\includegraphics[scale=0.53]{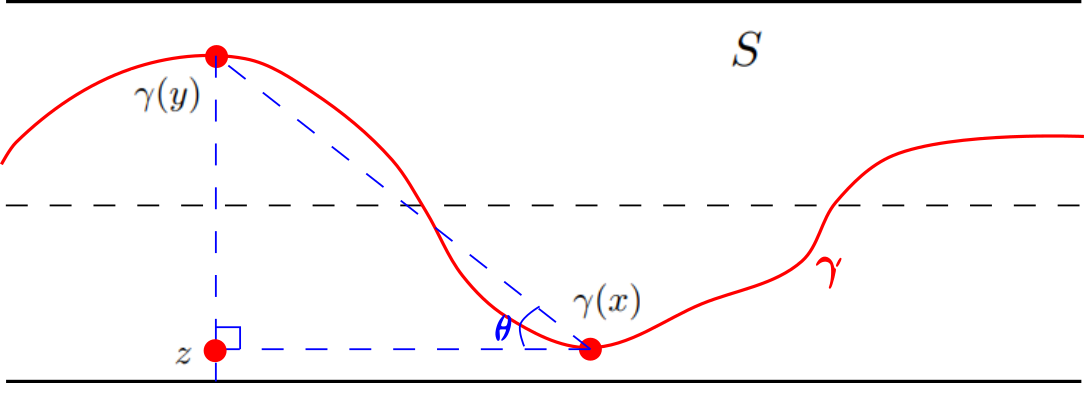}
	\caption{The construction in the proof of Lemma \ref{righttriangle}}
	\label{fig:lemma}
\end{figure}
\begin{proof}
	We may assume that $x$ is a position of local minimum
	 and $y$ is a position of a local maximum. Therefore, $g$ is strictly increasing in the interval $[x,y]$. By Lemma \ref{rect}, we immediately get 
	\begin{equation}\label{L52p1}
	L(\gamma;[x,y])\le(g(y)-g(x))+(y-x).
	\end{equation}
	 Consider the vertical line segment joining the complex points $-y$ and $\gamma(y)=-y+ig(y)$. Take $z$ to be the projection of $\gamma(x)=-x+ig(x)$ onto the carrier of the prementioned line segment. Thus, we costruct the right triangle with vertices $z,\gamma(x),\gamma(y)$ and denote by $\theta$ the angle at the vertex $\gamma(x)$ (see Figure \ref{fig:lemma}). At once, $\tan\theta=\frac{g(y)-g(x)}{y-x}$ and therefore, (\ref{L52p1}) gives
	\begin{equation}\label{L52p2}
	L(\gamma;[x,y])\le(\tan\theta+1)(y-x).
	\end{equation}
	As a result, we need an upper bound for $\tan\theta$ that does not depend on the choice of $x$ and $y$.
	
	Suppose that there exists no such bound. Then we are able to find two sequences $\{x_n\},\{y_n\}\subset[0,+\infty)$, where $x_n<y_n$ are successive positions of local extrema, for all $n\in\mathbb{N}$. Of course, we may assume that all $x_n$'s are positions of local minima, while all $y_n$'s are positions of local maxima. For each $n\in\mathbb{N}$, we proceed to the same construction with the projection $z_n$ and the corresponding angle $\theta_n$. For the contradiction of the claim, suppose that $\lim_{n\to+\infty}\tan\theta_n=+\infty$ or equivalently $\lim_{n\to+\infty}\theta_n=\frac{\pi}{2}$ (the costruction dictates that every angle $\theta_n\in(0,\frac{\pi}{2})$). Since $\gamma$ is contained inside a horizontal strip, the difference $g(y_n)-g(x_n)$ is always positive and bounded above by the width of the strip. Since $\tan\theta_n=\frac{g(y_n)-g(x_n)}{y_n-x_n}$ diverges, we get that $\lim_{n\to+\infty}(y_n-x_n)=0$. Keeping in mind the notation established in Section 3 and the fact that $\lim_{n\to+\infty}\theta_n=\frac{\pi}{2}$, we may then find, for each $n\in\mathbb{N}$, some number $t_n\in(x_n,y_n)$ such that $\lim_{n\to+\infty}\theta(t_n)=\frac{\pi}{2}$, where $\theta(t_n)$ is the angle formed between the tangent vector of $\gamma$ at $\gamma(t_n)$ (or its carrier line) and the positive horizontal semi-axis. However, trivially, $0<y_n-t_n<y_n-x_n$, which leads to $\lim_{n\to+\infty}(y_n-t_n)=0$. Therefore, through an application of \eqref{L52p1}, it follows that 
	$$
	\lim\limits_{n\to+\infty}L(\gamma;[t_n,y_n])\le\lim\limits_{n\to+\infty}(g(y_n)-g(t_n))=0,
	$$ 
	because of the continuity of $g$. Recall that each $y_n$ is a local extremum of $g$, which signifies that $\theta(y_n)=0$, for all $n\in\mathbb{N}$. Thus,
	$$\lim\limits_{n\to+\infty}\left|\frac{\theta(y_n)-\theta(t_n)}{L(\gamma;[t_n,y_n])}\right|=+\infty,$$
	and as a consequence, the Euclidean curvature of $\gamma$ is not bounded. Contradiction!
	
	Returning to our initial claim, this means that there is a $K>0$ such that $\tan\theta<K$, for every angle $\theta$ constructed through the above scenario. Setting $\Lambda=K+1$, we see that (\ref{L52p2}) gives the desired result. If we had taken $g$ to be decreasing in the interval $[x,y]$, the result would have followed in a similar fashion.
	
\end{proof}

We are now ready to prove Theorem \ref{T2} which we restate here:
\begin{theo}\label{T2p}
	Let $(\phi_t)$ be a semigroup in $\mathbb{D}$ with Denjoy-Wolff point $\tau\in\overline\D$. Let $z\in \D\setminus\{\tau\}$ and let $\tilde\gamma_z:[0,T_z)\to\mathbb{D}$, $0<T_z\leq +\infty$,  be the backward orbit of $(\phi_t)$ that starts from $z$. Then $\tilde\gamma_z$ is a hyperbolic quasi-geodesic  inside $\D$ if and only if it converges non-tangentially to a point of the unit circle.	
\end{theo}
\begin{proof}
		If $\tilde\gamma_z$ is a hyperbolic quasi-geodesic, then it can only converge to a point of the unit circle non-tangentially; see \cite[Remark 3.3]{asympt}.
		Now, we work towards the direct implication. 
		
		\medskip
		
		Part A: Non-elliptic semigroup.
		
Set $\sigma:=\lim_{t\to T_z}\tilde\gamma_z(t)\in\partial\mathbb{D}$. Consider $f$ to be the conformal mapping of $\mathbb{D}$ onto the horizontal strip 
	$$
	S=\left\{z\in\mathbb{C}:|\text{Im}z|<\frac{\pi}{2}\right\}
	$$ 
	such that $f(z)=0$ and $\sigma$ corresponds through $f$ to the prime end of $S$ determined by the negative semi-axis. By the hypothesis, the backward orbit $\tilde\gamma_z$ converges non-tangentially to $\sigma$. Hence, there exists $\theta\in(0,\frac{\pi}{2})$ such that
	\begin{equation}\label{T2p-5}
	|\text{Im}f(\tilde\gamma_z(t))|<\theta,\;\;\;t\in [0,T_z).
	\end{equation}
	By Theorem \ref{T1}, 
	\begin{equation}\label{T2p-4}
	|{\rm k_h}(\tilde\gamma_z,t)|\leq 4,\;\;\;\;t\in [0,T_z).
	\end{equation}
	Therefore, using (\ref{relation}) and (\ref{osgoodI}), we obtain for every 
	$t\in [0,T_z)$, 
	\begin{eqnarray}\label{T2p-3}
	|{\rm k}(f\circ\tilde\gamma_z,t)|&\leq & 4 \lambda_S(f\circ\tilde\gamma_z(t))+ \left |\frac{\partial}{\partial n}\log\lambda_S(f\circ\tilde\gamma_z(t))\right | \nonumber \\
	&\leq & 4 \lambda_S(f\circ\tilde\gamma_z(t))+4 \lambda_S(f\circ\tilde\gamma_z(t)) \\
	&\leq & \frac{8}{\cos({\rm Im}\,f\circ\tilde\gamma_z(t))} \leq
	\frac{8}{\cos \theta}.  \nonumber  
	\end{eqnarray}

	\medskip
	
From now on, we will use a different parametrization of the curve $f\circ\tilde\gamma_z$. 	
	Given the setting and by means of the construction in Subsection \ref{2.2}, we are allowed to write $f(\tilde\gamma_z(s))=-s+ig(s)$, $s\ge0$, for some  real analytic function $g:[0,+\infty)\to(-\theta,\theta)$; the new parameter $s$ runs in $[0,+\infty)$. Of course, the estimate of the curvature (\ref{T2p-3}) continues to hold for the new parametrization. 
The new parametrization of 	$f\circ\tilde\gamma_z$ induces through $f$ a new parametrization of $\tilde\gamma_z$. In the analysis below, the backward orbit
$\tilde\gamma_z$ is considered with this $s$-parametrization. 

	\medskip
	
	 Let $y\ge x\ge0$. By the conformal invariance of the hyperbolic length, 
	\begin{eqnarray}\label{T2p1}
		l_\mathbb{D}(\tilde\gamma_z;[x,y])&=&l_S(f\circ\tilde\gamma_z;[x,y])
		=\int\limits_{x}^{y}\lambda_S(f(\tilde\gamma_z(s)))|(f\circ\tilde\gamma_z)'(s)|ds\nonumber \\
		&=&\int\limits_{x}^{y}\frac{|(f\circ\tilde\gamma_z)'(s)|ds}{\cos(\text{Im}f(\tilde\gamma_z(s)))}.
	\end{eqnarray}
	So,
	\begin{eqnarray}\label{T2p2}
		l_\mathbb{D}(\tilde\gamma_z;[x,y])&\le&\int\limits_{x}^{y}\frac{|(f\circ\tilde\gamma_z)'(s)|ds}{\cos\theta}
		=\frac{1}{\cos\theta}L(f\circ\tilde\gamma_z;[x,y]).
	\end{eqnarray}
	Therefore, we now have to work with the Euclidean length of $f\circ\tilde\gamma_z$ between the points $f(\tilde\gamma_z(x))$ and $f(\tilde\gamma_z(y))$. The real function $g=\text{Im}(f\circ\tilde\gamma_z)$ attains finitely many local extrema between $x$ and $y$. So, let $\{s_1,s_2,\dots,s_N\}\subset(x,y)$ denote the set of positions of local extrema of $g$ between $x$ and $y$. The number $N$ depends on $x,y$. Without harming generality, we assume that $x<s_1<s_2<\dots<s_N<y$. Note that we can apply Lemma \ref{righttriangle} because of (\ref{T2p-3}). So applying Lemmas \ref{rect} and \ref{righttriangle}, we get
	\begin{eqnarray*}
		L(f\circ\tilde\gamma_z;[x,y])&=&L(f\circ\tilde\gamma_z;[x,s_1])\\
		&\;\;\;\;&+\sum\limits_{k=1}^{N-1}L(f\circ\tilde\gamma_z;[s_k,s_{k+1}])+L(f\circ\tilde\gamma_z;[s_N,y])\\
		&\le&2\theta+(s_1-x)+\Lambda\sum\limits_{k=1}^{N-1}(s_{k+1}-s_k)+2\theta+(y-s_N)\\
		&\le&C(y-x)+4\theta,
	\end{eqnarray*}
	where the constants $\Lambda$ and by extension $C=\max\{1,\Lambda\}$ are independent of $x,y$. As a result, there exists this constant $C$ such that
	$$
	L(f\circ\tilde\gamma_z;[x,y])\le C(y-x)+4\theta, \quad\text{for all }y\ge x\ge0.
	$$
	Combining this last relation with (\ref{T2p2}), we deduce that
	\begin{equation}\label{T2p3}
		l_\mathbb{D}(\tilde\gamma_z;[x,y])\le\frac{C}{\cos\theta}(y-x)+\frac{4\theta}{\cos\theta}.
	\end{equation}
	
	\medskip
	
	Now, we need to take one final essential step. Consider $\eta:[0,+\infty)\to S$ to be the curve with $\eta(s)=-s$. This curve obviously represents the negative real semi-axis and is a hyperbolic geodesic of $S$ (moreover, in our setting it is the image through $f$ of the hyperbolic geodesic of $\mathbb{D}$ joining $z$ and $\sigma$). Then
	\begin{equation}\label{T2p4}
	l_S(\eta;[x,y])=\int\limits_{x}^{y}\frac{|\eta'(s)|ds}{\cos(\text{Im}\,\eta(s))}=y-x,
	\end{equation}
	for all $y\ge x\ge0$. However, due to the fact that $\eta$ is a geodesic, we know that 
	\begin{equation}\label{T2p5}
	l_S(\eta;[x,y])=d_S(\eta(x),\eta(y))=d_S(-x,-y). 
	\end{equation}
	Plugging this information into (\ref{T2p3}), we obtain
	\begin{equation}\label{done}
	l_\mathbb{D}(\tilde{\gamma}_z;[x,y])\le\frac{C}{\cos\theta}d_S(\eta(x),\eta(y))+\frac{4\theta}{\cos\theta}.
	\end{equation}
	\begin{figure}
		\centering
		\includegraphics[scale=0.53]{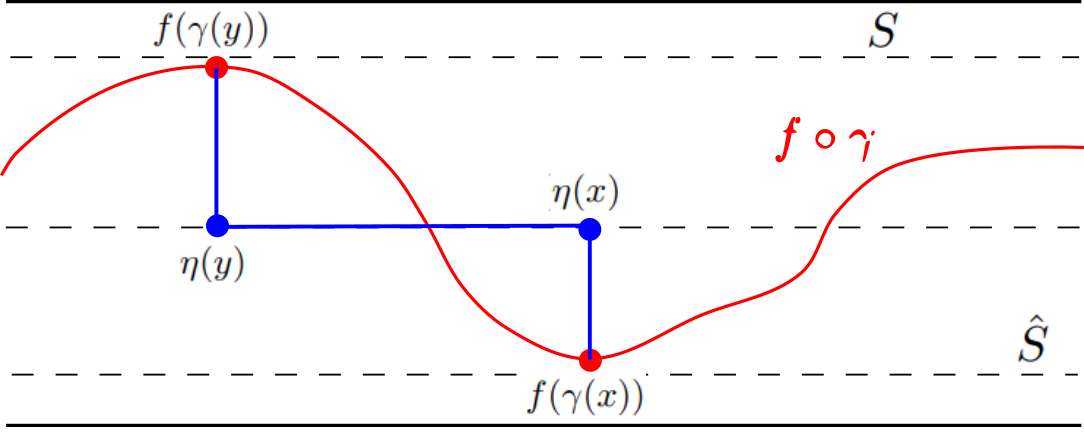}
		\caption{Part A: The hyperbolic geodesic parts inside $S$}
		\label{fig:geodesic}
	\end{figure}
	By the triangle inequality, 
	\begin{eqnarray}\label{T2p15}
	d_S(\eta(x),\eta(y))&\le&  d_S(\eta(x),f(\tilde\gamma_z(x)))+d_S(f(\tilde\gamma_z(x)),f(\tilde\gamma_z(y)))\nonumber\\&\;\;\;\;&+d_S(f(\tilde\gamma_z(y)),\eta(y)). 
	\end{eqnarray}
	The points $\eta(x)$ and $f(\tilde\gamma_z(x))$ share the same real part and as such, the hyperbolic geodesic of $S$ that joins them is the vertical segment $\{z\in S:\text{Re}z=-x\}$ (see Figure \ref{fig:geodesic}). But both these points lie inside the smaller horizontal strip $\hat{S}:=\{z\in\mathbb{C}:|\text{Im}\,z|<\theta\}$. As a result,
	\begin{eqnarray}
		d_S(\eta(x),f(\tilde\gamma_z(x)))&\le&d_S(-x-i\theta,-x+i\theta)
		=\int\limits_{-\theta}^{\theta}\frac{|(-x+is)'|ds}{\cos({\rm Im}\,(-x+is))} \nonumber \\
		&\le&\int\limits_{-\theta}^{\theta}\frac{ds}{\cos\theta}
		=\frac{2\theta}{\cos\theta}.
	\end{eqnarray}
	The same arguments can be applied on the points $\eta(y),f(\tilde\gamma_z(y))$, as well. Hence, going back to the triangle inequality  (\ref{T2p15}), we conclude that
	$$d_S(\eta(x),\eta(y))\le d_S(f(\tilde\gamma_z(x)),f(\tilde\gamma_z(y)))+\frac{4\theta}{\cos\theta},$$
	for all $y\ge x\ge0$. Finally, tracing back our steps to (\ref{done}) and making use of the conformal invariance of the hyperbolic distance, we find
	\begin{eqnarray}
		l_\mathbb{D}(\tilde\gamma_z;[x,y])&\le&\frac{C}{\cos\theta}d_S(f(\tilde\gamma_z(x)),f(\tilde\gamma_z(y)))+\frac{4\theta C}{\cos^2\theta}+\frac{4\theta}{\cos\theta} \\
		&=&Ad_\mathbb{D}(\tilde\gamma_z(x),\tilde\gamma_z(y))+B, \nonumber
	\end{eqnarray}
	for all $y\ge x\ge0$, where 
	$$A=\frac{C}{\cos\theta}\quad\text{ and }\quad B=\frac{4\theta(C+\cos\theta)}{\cos^2\theta}.$$
	Therefore, $\tilde\gamma_z$ is a hyperbolic quasi-geodesic and the desired result is proved.
	
	\medskip
	
		Part B: Elliptic semigroup.
		
By Part A of this proof, every non-tangential backward orbit of a non-elliptic semigroup in $\D$ is a hyperbolic quasi-geodesic inside $\D$. Using a conformal mapping
of $\D$ onto the right half-plane $\Ha=\{z\in\C: {\rm Re}\,z>0\}$, we easily conclude that the same result holds for non-elliptic semigroups in $\Ha$. 

Let $(\phi_t)$ be an elliptic semigroup in $\D$. By applying a conformal automorphism of $\D$, we may assume that the Denjoy-Wolff point of $(\phi_t)$ is $\tau=0$. Let $\tilde\gamma_z:[0,T_z)\to\D$ be a backward orbit starting from $z\in\D\setminus\{0\}$. We assume that $\tilde\gamma_z$ converges non-tangentially to a point $\sigma\in\partial \D$, as $t\to T_z$. By applying a rotation, we may assume that $\sigma=1$. 

\medskip

We will use a method (see \cite[Prop. 10.7.1]{book} and \cite{Gum}), that associates a non-elliptic semigroup in $\Ha$  to a given elliptic semigroup in $\D$: There exists
a unique non-elliptic semigroup $(\psi_t)$ in $\Ha$ with Denjoy-Wolff point $\tilde\tau=\infty$ so that
\begin{equation}\label{T2PBp1}
e^{-\psi_t(\zeta)}=\phi_t(e^{-\zeta}),\;\;\;\zeta\in\Ha,\;t\geq 0.
\end{equation}
Set $F(\zeta)=e^{-\zeta}$. The function $F$ maps the strip
$$
\hat{S}=\{z\in\C:|{\rm Im}\,z|<\pi\}
$$
conformally onto $\C\setminus (-\infty,0]$. We denote by $F^{-1}$ the inverse function. The half-disk 
$$
\Delta=\left\{\zeta\in\C: |\zeta|<\frac{\pi}{3},\;\;{\rm Re}\,\zeta>0\right\}
$$
is mapped by $F$ conformally onto a neighborhood $N$ of $1$ in $\D$. Note that the relative closure of $N$ with respect to the unit disk lies inside the half-disk
$$
\D_+=
\{\zeta\in\D:\;\;{\rm Re}\;\zeta>0\}. 
$$
Since $\lim_{t\to T_z}\tilde\gamma_z(t)=1$, there exists a $t_o\geq 0$ such that for every $t\geq t_o$, $\tilde\gamma_z(t)\in N$. Set $\tilde\gamma_z(t_o)=z_o$. If we prove that the backward orbit $\tilde\gamma_{z_o}$ is a hyperbolic quasi-geodesic, then $\tilde\gamma_z$ will also be a hyperbolic quasi-geodesic; see \cite[Remark 6.3.3]{book}. So, we assume that $t_o=0$ and thus $z_o=z$ and $\tilde\gamma_z([0,T_z))\subset N$. 

\medskip

\begin{figure}
	\centering
	\includegraphics[scale=0.45]{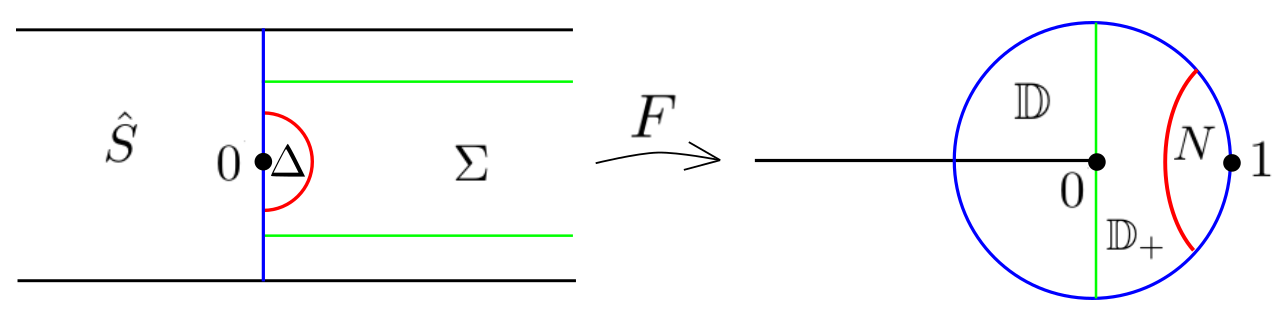}
	\caption{Part B: The mapping properties of $F$}
	\label{fig:lifting}
\end{figure}

Consider the curve 
$$
\delta(t):=F^{-1}(\tilde\gamma_z(t)),\;\;\;t\in [0,T_z).
$$
Note that $\delta$ lies in the half-strip
$$
\Sigma=\left\{\zeta\in \C: |{\rm Im}\,\zeta|<\frac{\pi}{2},\;\;\;{\rm Re}\,\zeta>0\right\}
$$
and that $F(\Sigma)=\D_+$ (for the whole construction see Figure \ref{fig:lifting}). The curve $\delta$ starts from the point $\tilde z:=F^{-1}(z)$ and converges to $0$ as $t\to T_z$. Moreover, since $F$ is conformal in $\hat{S}$, $\delta$ converges non-tangentially to the imaginary axis. The equality (\ref{T2PBp1}), for $\zeta=\tilde z$, becomes
\begin{equation}\label{T2PBp2}
e^{-\psi_t(\tilde z)}=\phi_t(e^{-\tilde z})=\phi_t(z).
\end{equation}
For $t\in(-T_z,0)$, $\psi_t(\tilde z)$ is defined by the formula $\psi_t(\tilde z)=\psi_{-t}^{-1}(\tilde z)$, and by real analyticity, (\ref{T2PBp2}) holds for every $t\in (-T_z, \infty)$. 
By (\ref{T2PBp2}) and the definition of $\delta$, for every $t\in [0,T_z)$,
\begin{eqnarray}\label{T2PBp3}
\psi_t^{-1}(\tilde z)=\psi_{-t}(\tilde z)=F^{-1}(\phi_{-t}(z)) 
= F^{-1}(\tilde\gamma_z(t))=\delta(t).
\end{eqnarray}	
This means that $\delta$ is the backward orbit of the semigroup $(\psi_t)$ in $\Ha$ starting from $\tilde z$. Therefore, by the remark at the beginning of Part B,  $\delta$ is a hyperbolic quasi-geodesic inside $\Ha$. So, there exist $A\geq 1$ and $B\geq 0$ such that
\begin{equation}\label{T2PBp5}
l_{\Ha}(\delta;[t_1,t_2])\le A\; d_{\Ha}(\delta(t_1),\delta(t_2))+B, \quad\text{for all } \;0\leq\;t_1\le t_2<T_z.
\end{equation}

\medskip

It follows from standard estimates for the hyperbolic metric (cf. \cite[\S 6.6]{book})
that there exist absolute  constants $C_1, C_2\geq 1$ such that
\begin{equation}\label{T2PBp6}
\lambda_\Sigma(\zeta)\leq C_1\;\lambda_{\Ha}(\zeta),\;\;\;\zeta \in \Sigma\cap D\left(0,\frac{\pi}{3}\right)
\end{equation}
and 
\begin{equation}\label{T2PBp7}
d_{\D_+}(\zeta,w)\le C_2\; d_{\D}(\zeta,w),\;\;\;\zeta,w \in N.
\end{equation}
The inequalities (\ref{T2PBp6}), (\ref{T2PBp7}) imply that
\begin{equation}\label{T2PBp8}
l_\Sigma(\delta;[t_1,t_2])\leq C_1\;l_{\Ha}(\delta;[t_1,t_2]),\;\;\;\;0\leq\;t_1\le t_2<T_z
\end{equation}
and 
\begin{equation}\label{T2PBp9}
d_{\D_+}(\tilde\gamma_z(t_1),\tilde\gamma_z(t_2))\leq C_2\;d_{\D}(\tilde\gamma_z(t_1),\tilde\gamma_z(t_2)),\;\;\;0\leq\;t_1\le t_2<T_z.
\end{equation}
Now, (\ref{T2PBp5}),  (\ref{T2PBp8}),  (\ref{T2PBp9}), the conformal invariance, and the domain monotonicity of the hyperbolic metric imply that for $0\leq\;t_1\le t_2<T_z$, 
\begin{eqnarray}\label{T2PBp10}
l_{\D}(\tilde\gamma_z;[t_1,t_2]) &\leq & l_{\D_+}(\tilde\gamma_z;[t_1,t_2])=l_\Sigma(\delta;[t_1,t_2])  \nonumber \\
&\leq & C_1\;l_{\Ha}(\delta;[t_1,t_2])\leq C_1 A\;d_{\Ha}(\delta(t_1),\delta(t_2))+C_1B   \nonumber\\
&\leq &   C_1 A\;d_{\Sigma}(\delta(t_1),\delta(t_2))+C_1B  \\
&= &   C_1 A\;d_{\D_+}(\tilde\gamma_z(t_1),\tilde\gamma_z(t_2))+C_1B \nonumber \\       
 &\leq &  C_1C_2 A\;d_{\D}(\tilde\gamma_z(t_1),\tilde\gamma_z(t_2))+C_1B.  \nonumber
\end{eqnarray}
Hence $\tilde\gamma_z$ is a hyperbolic quasi-geodesic inside $\D$.
\end{proof}

	We now use Theorem \ref{T2} to prove the following result  about full orbits.

\begin{prop}\label{T2P}
	Let $(\phi_t)$ be a non-elliptic semigroup in $\mathbb{D}$ and let  $\hat{\gamma}_z:(-T_z,+\infty)\to\mathbb{D}$ be a full orbit. Then, $\hat{\gamma}_z$ is a hyperbolic quasi-geodesic if and only if  $\hat{\gamma}_z$ converges non-tangentially both to a point of the unit circle as $t\to-T_z$ and to the Denjoy-Wolff point as $t\to+\infty$.
\end{prop}

\begin{proof}
	Suppose first that $\hat{\gamma}_z$ is a hyperbolic quasi-geodesic. Then, trivially, the forward and the backward orbits starting from $z$ are 
	hyperbolic quasi-geodesics. By \cite[Theorem 17.3.3]{book}, $\hat{\gamma}_z$ converges non-tangentially to $\tau$ as $t\to+\infty$.  By Theorem \ref{T2}, $\hat{\gamma}_z$ converges non-tangentially to a point of the unit circle as $t\to-T_z$. 
	
	\medskip
	
	Conversely, let $\gamma_z$, $\tilde\gamma_z$ be the forward and the 
	backward orbits forming $\hat{\gamma}_z$. Recall that
	$$
	\hat{\gamma}_z(t)=\begin{cases} \tilde{\gamma}_z(-t),\;\;\; t\in(-T_z,0],\\ \gamma_z(t), \;\;\;\;\;\;t\in[0,+\infty).
	\end{cases}
	$$
	By assumption,  both  $\gamma_z$ and  $\tilde\gamma_z$ converge non-tangentially. So, by \cite[Theorem 17.3.3]{book} and Theorem \ref{T2}, they are both hyperbolic quasi-geodesics. Therefore, there exist $A_1,A_2\geq 1$ and $B_1,B_2\geq 0$ such that
	\begin{equation}\label{T2Pp1}
	l_{\D}(\gamma_z;[t_1,t_2])\le A_1\cdot d_{\D}(\gamma_z(t_1),\gamma_z(t_2))+B_1, \quad\text{for } \;0\leq t_1\le t_2<+\infty
	\end{equation}
	and
	\begin{equation}\label{T2Pp2}
	l_{\D}(\tilde\gamma_z;[t_1,t_2])\le A_2\cdot d_{\D}(\tilde\gamma_z(t_1),\tilde\gamma_z(t_2))+B_2, \quad\text{for } \;0\leq t_1\le t_2<T_z.
	\end{equation} 
To prove the analogous inequality for the full orbit, we will only deal with the case	$-T_z<t_1<0<t_2<+\infty$ because the rest are trivial. Then we have
\begin{eqnarray}\label{T2Pp3}
	l_\mathbb{D}(\hat{\gamma}_z;[t_1,t_2])&=&l_\mathbb{D}(\hat{\gamma}_z;[t_1,0])+l_\mathbb{D}(\hat{\gamma}_z;[0,t_2])  \nonumber  \\
	&=&l_\mathbb{D}(\tilde{\gamma}_z;[0,-t_1])+l_\mathbb{D}(\gamma_z;[0,t_2])   \nonumber\\
	&\le&A_2d_\mathbb{D}(z,\tilde{\gamma}_z(-t_1))+B_2+A_1d_\mathbb{D}(z,\gamma_z(t_2))+B_1 \nonumber\\
	&\le&A\left(d_\mathbb{D}(z,\tilde{\gamma}_z(-t_1))+ d_\mathbb{D}(z,\gamma_z(t_2))\right)+B,
	\end{eqnarray}
where $A=\max\{A_1,A_2\}$ and $B=B_1+B_2$. 

Let $h$ be the Koenigs function of $(\phi_t)$ and $\Omega=h(\D)$. By the conformal invariance of the hyperbolic distance and the triangle inequality,
$$
d_\mathbb{D}(z,\tilde{\gamma}_z(-t_1))+ d_\mathbb{D}(z,\gamma_z(t_2))= 
d_\Omega(h(z),h(z)+t_1)+ d_\Omega(h(z),h(z)+t_2)
$$
$$\leq  
d_\Omega(h(z),h(z)+t_2)+ d_\Omega(h(z)+t_1,h(z)+t_2)+ d_\Omega(h(z),h(z)+t_2).
$$
By Lemma \ref{L3points}, 
$$
d_\Omega(h(z),h(z)+t_2)\leq d_\Omega(h(z)+t_1,h(z)+t_2).
$$
Hence
\begin{eqnarray}\label{T2Pp4}
d_\mathbb{D}(z,\tilde{\gamma}_z(-t_1))+ d_\mathbb{D}(z,\gamma_z(t_2)) & \leq & 3d_\Omega(h(z)+t_1,h(z)+t_2)  \nonumber \\ &=& 3d_{\D}(\hat{\gamma}_z(t_1),\hat{\gamma}_z(t_2)).  
\end{eqnarray}
Now (\ref{T2Pp3}) and (\ref{T2Pp4})  give
\begin{equation}
l_\mathbb{D}(\hat{\gamma}_z;[t_1,t_2])\le 3Ad_{\D}(\hat{\gamma}_z(t_1),\hat{\gamma}_z(t_2))+B
\end{equation}
and hence $\hat{\gamma}_z$ is a hyperbolic quasi-geodesic.
\end{proof}


\section{{\bf Initial speed}}

In this section, we are going to deal with the \textit{initial speed} of a semigroup.  From the very definition of a semigroup, $\phi_t(z)$ approaches the starting point $z$, as $t\to0^+$. We enquire about the rate of this convergence and we will prove Theorem \ref{T3}.
 Our proof relies heavily on the harmonic measure and some of its estimates, while also containing considerations on the geometry of the Koenigs domain $\Omega$ and its prime ends. For the theory of prime ends, we refer to \cite{book}, \cite{CL}, \cite{pomm}.  

For $t\ge0$ and $\sigma\in\overline{\mathbb{D}}$, we define $$
\al(t,\sigma):=\{\phi_s(\sigma):s\in[0,t]\}.
$$ 
We start with two lemmas. In the first one, the expression ``nearly every $\sigma\in\partial \D$" means ``except for a set of zero logarithmic capacity".
For logarithmic capacity, we refer to \cite{CL} or \cite{Garnett}.

\begin{lm}\label{Lemma1}
	Let $(\phi_t)$ be a semigroup in $\mathbb{D}$. Then for every $t\ge0$ and nearly every $\sigma\in\partial\mathbb{D}$,
	\begin{equation}
		\limsup\limits_{z\to\sigma}|\phi_t(z)-z|\le\textup{diam}\left[\al(t,\sigma)\right].
	\end{equation}
\end{lm}  
\begin{proof}
	Let $h$ be the Koenigs function of $(\phi_t)$ and set $\Omega=h(\mathbb{D})$. At first, we assume that $(\phi_t)$ is a non-elliptic semigroup and thus $h(\phi_t(z))=h(z)+t$, for all $t\ge0$ and all $z\in\overline{\mathbb{D}}$. Since $h$ is univalent, we know that $h(\sigma):=\angle\lim_{z\to\sigma}h(z)\in\mathbb{C}$ for nearly every $\sigma\in\partial\mathbb{D}$; (see e.g. \cite[p.56]{CL}).  Choose $\sigma$ to be such a boundary point and fix some $t>0$ (for $t=0$ the desired result is trivial). Let $\{z_n\}\subset\mathbb{D}$ be such that $$
	\lim\limits_{n\to+\infty}z_n=\sigma \;\;\;\hbox{ and  }\;\;\; \limsup\limits_{z\to\sigma}|\phi_t(z)-z|=\lim\limits_{n\to+\infty}|\phi_t(z_n)-z_n|.
	$$
	 It is possible that $h(z_n)$ does not converge to a single point of $\partial\Omega$, as $n\to+\infty$. Nevertheless, by passing to a subsequence, we may assume, without loss of generality, that $\lim_{n\to+\infty}h(z_n)=w_0\in\partial\Omega\cup \{\infty\}$. Therefore, the point $w_0$ belongs to the impression $I(h,\sigma)$ of the prime end of $\Omega$ corresponding through $h^{-1}$ to $\sigma$. Due to the fact that $\Omega$ is convex in the positive direction, its geometry dictates that $I(h,\sigma)$ is either a singleton $\{h(\sigma)\equiv w_0\}$, or a horizontal segment of the form $[q,h(\sigma)]$, or even a horizontal half-line emanating from $h(\sigma)$. Eitherway, we have $h(z_n)+t\to w_0+t$. We distinguish three cases:
	
	\medskip
	
	\textit{Case 1:} $w_0+t\in\Omega$.
	
	Then $h^{-1}$ is continuous at $w_0$ and therefore 
	$$
	\phi_t(z_n)=h^{-1}(h(z_n)+t)\to h^{-1}(w_0+t).
	$$ 
	In particular, we can see by the shape of $I(h,\sigma)$ that $h(\sigma)$ is between $w_0$ and $w_0+t$. As a result, there exists some $s\in(0,t)$ such that $w_0+t=h(\sigma)+s$. Then 
	\begin{eqnarray*}
	\limsup\limits_{z\to\sigma}|\phi_t(z)-z|&=&\lim\limits_{n\to+\infty}|\phi_t(z_n)-z_n|\\
	&=&|h^{-1}(w_0+t)-\sigma|\\
	&=&|h^{-1}(h(\sigma)+s)-\sigma|\\
	&=&|\phi_s(\sigma)-\sigma|\\
	&\le&\textup{diam}\left[\al(s,\sigma)\right]\\
	&\le&\textup{diam}\left[\al(t,\sigma)\right],			
	\end{eqnarray*}
	with the last inequality being true because $s<t$. Hence, we have the desired result.

	\medskip
	
	\textit{Case 2:} $w_0+t\in\partial\Omega\setminus I(h,\sigma)$.
	
	In this case the proof is similar, but we lack the continuity, so we proceed to the following claim. We claim that for sufficiently small $r>0$, the Koenigs domain $\Omega$ must contain either a half disk of the form 
	$$
	\Delta^+=\{w:|w-(w_0+t)|<r, \textup{Im}\,w>\textup{Im}\,w_0\},
	$$
	 or of the form 
	 $$
	 \Delta^-=\{w:|w-(w_0+t)|<r, \textup{Im}\,w<\textup{Im}\,w_0\}
	 $$
	 (or even both, of course). Otherwise, there would exist two sequences $\{w_n\},\{\tilde{w_n}\}\subset\mathbb{C}\setminus\Omega$ with $$
	 \textup{Im}\,w_n>\textup{Im}\,w_0>\textup{Im}\,\tilde{w_n}\;\;\;\hbox{  and   }\;\;\; \lim\limits_{n\to+\infty}w_n=\lim\limits_{n\to+\infty}\tilde{w_n}=w_0+t.
	 $$
	  By the convexity of $\Omega$, this would mean that all the half-lines 
	  $$
	  \{w_n+t:t\le0\},\;\;\;\{\tilde{w_n}+t:t\le0\}
	  	$$ 
	  	would lie in $\mathbb{C}\setminus\Omega$. But $w_0+t$ lies to the right of $h(\sigma)$ which leads to the conclusion that $w_0+t\in I(h,\sigma)$. Contradiction!
	
	Therefore the claim is proved and without loss of generality, we may pick a sufficiently small $r>0$ and write that $\Omega$ has a prime end $P_t$ determined by circular arcs 
	$$C_n=\{w:|w-(w_0+t)|=r_n, \textup{Im}\,w>\textup{Im}\,w_0\},$$
	 where $\{r_n\}\subset(0,r)$ is decreasing to $0$. Setting $\sigma_t=h^{-1}(P_t)$, we get $I(h,\sigma_t)=\{w_0+t\}$ and the extension of $h^{-1}$ at $w_0+t$ is rendered continuous. Consequently, $\lim_{n\to+\infty}h^{-1}(h(z_n)+t)=\sigma_t$. Working as in the previous case, we are once again led to the desired conclusion.
	
	\medskip

	\textit{Case 3:} $w_0+t\in I(h,\sigma)$.

	Note that this case includes the possibility that $w_o=\infty$. 
	Consider $\{C_n\}$ to be a null chain of crosscuts determining the prime end $\hat{h}(\sigma)$ that corresponds to $\sigma$. Let $V_n$ be the component of $\Omega\setminus C_n$ that does not contain $C_1$. Observe that $w_0+t\in\overline{V_n}$, for all $n\in\mathbb{N}$. By passing to subsequences of $\{z_n\}$ and $\{C_n\}$, we are allowed to assume that $h(z_n)+t\in V_n$, for every $n\in\mathbb{N}$. Directly, $h^{-1}(h(z_n)+t)\in h^{-1}(V_n)$. But $\{h^{-1}(C_n)\}$ is the corresponding null chain determining $\sigma$. As a consequence, $\lim_{n\to+\infty}h^{-1}(h(z_n)+t)=\sigma$ and therefore 
	$$
	\limsup\limits_{z\to\sigma}|\phi_t(z)-z|=|\sigma-\sigma|=0,
	$$ 
	with the desired result following trivially.

\medskip

	So, in any case, the result is true for non-elliptic semigroups. Now, we move on to the case where $(\phi_t)$ is elliptic. Let $\mu\in\mathbb{C}$, with $\textup{Re}\mu>0$, be its spectral value. Then the Koenigs function is $\mu$-spirallike and $e^{-\mu t}\Omega\subset\Omega$, for all $t\ge0$. The proof remains almost identical. We mention some key differences. For an elliptic semigroup, the corresponding impression $I(h,\sigma)$ will be a spiroid segment $\{e^{-\mu t}h(\sigma): t\in[t_o,0]\}$, where $t_o\in[-\infty,0]$ and $h(\sigma)$ again denotes the angular limit, as $z\to\sigma$. Again we distinguish the same three cases, with Cases 1 and 3 being implied through similar arguments. For Case 2, the key difference is that the ``half-disks'' will be either of the form
	$$\Delta^+=\{w:|w-e^{-\mu t}w_0|<r, \arg_\mu(w)>\arg_\mu(w_0)\},$$
	or of the form
	$$\Delta^-=\{w:|w-e^{-\mu t}w_0|<r, \arg_\mu(w)<\arg_\mu(w_0)\}.$$
	Here $\arg_\mu(w)$ denotes the $\mu$-spirallike argument of $w\in \mathbb C\setminus \{0\}$. That is, $w=e^{-\mu t}\,e^{i\arg_\mu(w)},\;-\pi\leq \arg_\mu(w)<\pi$; see \cite[Chapter 13]{book}.

	Other than that, the proof again follows similar steps.
\end{proof}

\medskip

\begin{lm}\label{Lemma2}
	Let $(\phi_t)$ be a semigroup in $\mathbb{D}$ with infinitesimal generator $G$ and Denjoy-Wolff point $\tau$. Then for every $t\ge0$ and every $\sigma\in\partial\mathbb{D}${\rm :}
	\begin{enumerate}
		\item[\textup{(a)}] \textup{diam}$\left[\al(t,\sigma)\right]\le 16 \sqrt{|G(0)|}\;\sqrt{t}$, if $(\phi_t)$ is non-elliptic,
		\item[\textup{(b)}] $\textup{diam}\left[\al(t,\sigma)\right]\le\frac{16\sqrt{10}}{1-|\tau|}\;\sqrt{|G'(\tau)|}\;\sqrt{t}$, if $(\phi_t)$ is elliptic.
	\end{enumerate}
\end{lm}
\begin{proof}
	(a) Suppose that $(\phi_t)$ is non-elliptic with Koenigs function $h$ and $\Omega=h(\mathbb{D})$. Then $h(\phi_t(z))=h(z)+t$, for all $z\in\overline{\mathbb{D}}$ and all $t\ge0$. If $\sigma$ is a fixed point of the semigroup, then $\phi_t(\sigma)=\sigma$, for all $t\ge0$, and the result follows trivially. Suppose that $\sigma$ is not a fixed point of $(\phi_t)$ something that holds for nearly every $\sigma\in\partial\mathbb{D}$. Then the angular limit $h(\sigma)=\angle\lim_{z\to\sigma}h(z)$ exists in $\mathbb{C}$. Fix $t>0$ (since for $t=0$ the result is trivial) and set $\al=\al(t,\sigma)$ and $d=\text{diam}[\al]$ for the sake of brevity. Obviously $d\in(0,2]$. Then, we may find an arc $\al^*\subset \partial\mathbb{D}$ such that $\textup{diam}[\al^*]=d$ (in the extremal case when $d=2$, we take $\al^*$ to be a half-circle). Then
	\begin{equation}\label{Lemma2p1}
	\omega(0,\al^*,\mathbb{D})=\frac{|\al^*|}{2\pi}=\frac{1}{\pi}\arcsin\left(\frac{d}{2}\right),
	\end{equation}
	where $|\cdot|$ denotes arc-length.	 By (\ref{Lemma2p1}) and Lemma \ref{solynin}, we have
	\begin{equation}\label{Lemma2p2}
		d=2\sin\left(\pi\omega(0,\al^*,\mathbb{D})\right)
		\le2\pi\omega(0,\al^*,\mathbb{D})
		\le2\pi\omega(0,\al,\mathbb{D}\setminus \al).
	\end{equation}

\medskip

	Consider the horizontal segment $\beta:=[h(\sigma),h(\sigma)+t]$. Note that, in general, a part of this segment lies on the boundary $\partial\Omega$ and the rest inside $\Omega$. Let $\{z_n\}\subset\mathbb{D}$ be a sequence such that $z_n\to\zeta$,  where $\zeta$ is an interior point of $\al$ (and thus $\zeta\ne\sigma$). We have that $I(h,\zeta)=\{h(\zeta)\}$, since otherwise $I(h,\zeta)$ would have been either a horizontal segment or a horizontal half-line and the convexity of $\Omega$ would lead to $h(\sigma)\in I(h,\zeta)$ and then, to $\sigma=\zeta$. Contradiction! So, indeed, $I(h,\zeta)$ is a singleton and thus $h(z_n)\to h(\zeta)$, as $n\to+\infty$. In fact, $h(\zeta)$ is an interior point of $\beta$.
	
	\medskip

	 Set
	$$u(z)=\omega(z,\al,\mathbb{D}\setminus \al) \quad\text{ and }\quad v(z)=\omega(h(z),\beta,\Omega\setminus\beta).$$
	Then $u$ and $v$ are two harmonic functions defined on $\mathbb{D}\setminus \al$. Trivially, $\limsup_{n\to+\infty} u(z_n)\le1$. In addition, $\lim_{n\to+\infty} v(z_n)=1$, since $h(\zeta)$ is an interior and accessible point of $\beta$ and thus a regular  point (for the Dirichlet problem) of $\partial(\Omega\setminus\beta)$.
	
	On the other hand, if $\zeta'\in\partial\mathbb{D}\setminus \al$ and $\{z_n'\}\subset\mathbb{D}$ is a sequence with $z_n'\to\zeta'$, as $n\to+\infty$, then obviously, $\liminf_{n\to+\infty} v(z_n')\ge0$, whereas $\lim_{n\to+\infty} u(z_n')=0$, since $\partial\mathbb{D}\setminus \al$ is a circular arc which does not contain its endpoints. Therefore, for all points $\zeta$ that are either interior points of $\al$, or belong to $\partial\mathbb{D}\setminus \al$, we see that $\limsup_{z\to\zeta}[u(z)-v(z)]\le0$. As a result, this inequality holds for nearly every $\zeta\in\partial(\mathbb{D}\setminus \al)$. By the maximum principle for harmonic functions, we get $u(z)\le v(z)$, for all $z\in\mathbb{D}\setminus \al$. Taking $z=0$, this implies
	\begin{equation}\label{Lemma2p3}
	\omega(0,\al,\mathbb{D}\setminus \al)\le\omega(h(0),\beta,\Omega\setminus\beta).
	\end{equation}
	
	\medskip
	
	\begin{figure}
		\centering
		\includegraphics[scale=0.3]{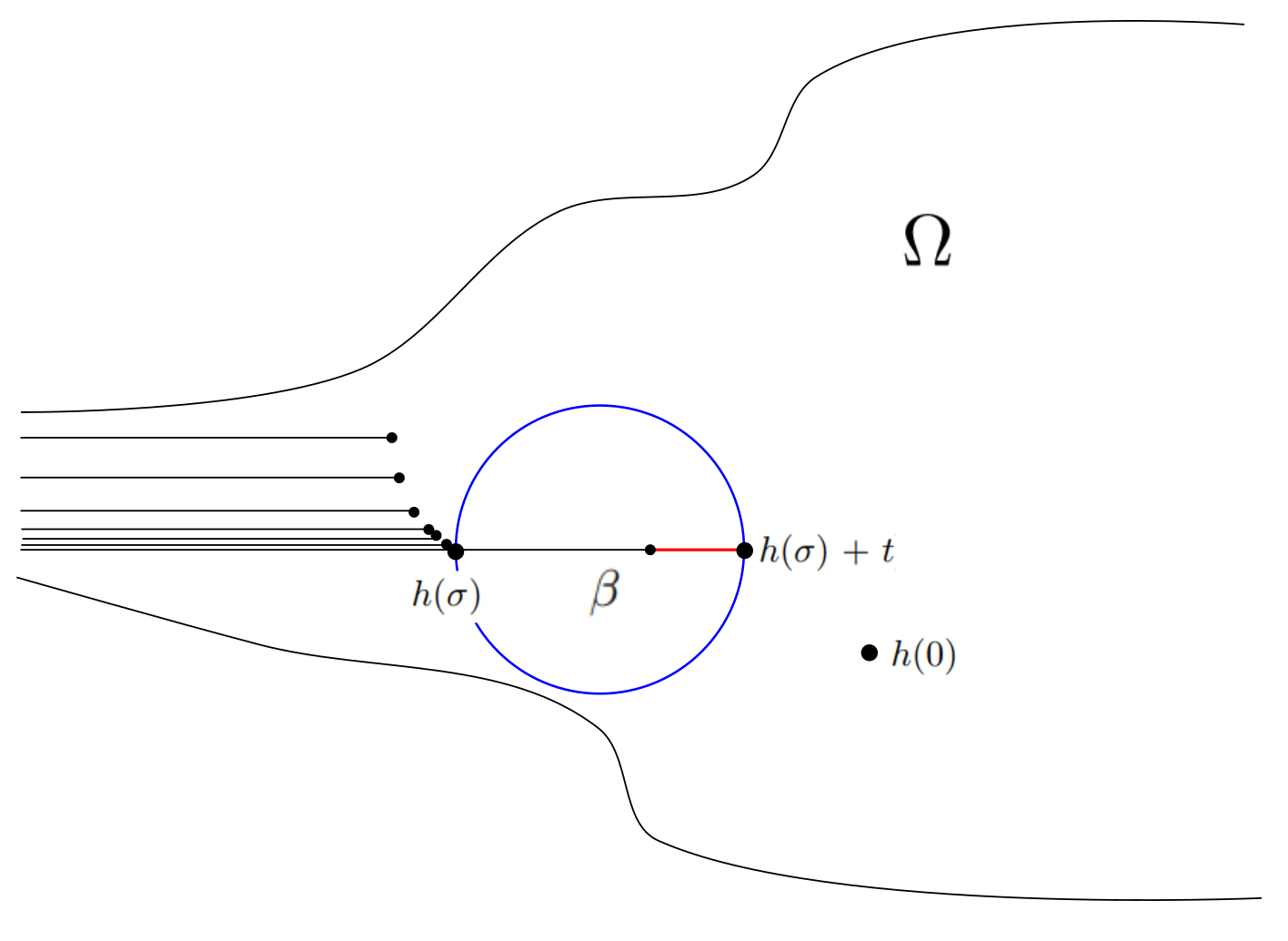}
		\caption{Non-elliptic case}
		\label{fig:non-elliptic initial}
	\end{figure}
	
	Suppose that the initially fixed $t$ satisfies $t<\frac{\text{dist}(h(0),\partial\Omega)}{2}$. Then 
	\begin{eqnarray*}
	\frac{t}{2}&<&\frac{\text{dist}(h(0),\partial\Omega)}{2}-\frac{t}{2} \le\frac{|h(\sigma)-h(0)|}{2}-\frac{t}{2}\\ &\leq & |h(\sigma)-h(0)|-\frac{t}{2} \le\left|\left(h(\sigma)+\frac{t}{2}\right)-h(0)\right|.\nonumber
	\end{eqnarray*}
	Therefore, the closure of the disk $D(h(\sigma)+\frac{t}{2},\frac{t}{2})$ contains $\beta$ and does not contain $h(0)$ (see Figure \ref{fig:non-elliptic initial}). By Lemma \ref{disk-lemma}, the triangle inequality, the Koebe distortion theorem (see e.g. \cite[Theorem 3.4.9]{book}) and (\ref{hG nonelliptic}), 
	\begin{eqnarray}\label{Lemma2p4}
		\omega(h(0),\beta,\Omega\setminus \beta)&\le &\frac{4}{\pi}\;\frac{1}{\sqrt{{\rm dist}\,(h(0),\partial(\Omega\setminus\beta))}}\;\sqrt{\frac{t}{2}} \\
		&\leq & \frac{2\sqrt{2}}{\pi}\;\frac{1}{\sqrt{{\rm dist}\,(h(0),\partial\Omega)-t}}\;\sqrt{t} \nonumber \\
	&	\le & \frac{4}{\pi}\;\frac{1}{\sqrt{{\rm dist}\,(h(0),\partial\Omega)}}\;\sqrt{t}
	\nonumber \\
	&\leq & \frac{8}{\pi}\;\frac{1}{\sqrt{|h'(0)|}}\;\sqrt{t} \nonumber \\
	&=&   \frac{8}{\pi}\;\sqrt{|G(0)|}\;\sqrt{t}.
	\nonumber
	\end{eqnarray}
	Combining (\ref{Lemma2p2}), (\ref{Lemma2p3}), (\ref{Lemma2p4}),  we find
	\begin{equation}\label{Lemma2p6}
	\text{diam}\left[\al(t,\sigma)\right]=d\le 16\;\sqrt{|G(0)|}\;\sqrt{t}.
	\end{equation}
	
	\medskip
	
	If $t\ge\frac{\text{dist}(h(0),\partial\Omega)}{2}$, then 
	\begin{eqnarray}\label{Lemma2p7}
	\text{diam}\left[\al(t,\sigma)\right]&\le & 2=\frac{2\sqrt{|h'(0)|}}{\sqrt{|h'(0)|}}\le\frac{4}{\sqrt{|h'(0)|}}\sqrt{\text{dist}(h(0),\partial\Omega)}  \\
	&\le & 4\sqrt{2} \sqrt{|G(0)|}\sqrt{t}. \nonumber
	\end{eqnarray}
	As a result, for each $t>0$, we get $\text{diam}[\al(t,\sigma)]\le 16\sqrt{|G(0)|}\;\sqrt{t}$.
	
	\medskip

	(b) Now, suppose that $(\phi_t)$ is elliptic with Denjoy-Wolff point $\tau\in\D$. Again, if $t=0$ or $\sigma$ is a boundary fixed point of the semigroup, the result follows trivially. So we fix some $t>0$ and consider that $\sigma$ is not fixed, and thus the angular limit $h(\sigma)=\angle\lim_{z\to\zeta}h(z)$ exists in $\mathbb{C}$. The proof in this case follows a similar procedure as in (a) except for the fact that now instead of line segments, we deal with spiroid segments. This geometric difference causes considerable complications. 
	
	\medskip
	
	Assume first that $\tau=0$.
	Let $\mu\in\mathbb{C}$, with $\text{Re}\mu>0$, be the spectral value of the semigroup. In a similar fashion as above, we may reach the point
	\begin{equation}\label{Lemma2p10}
	\text{diam}\left[\al(t,\sigma)\right]\le 2\pi\,\omega(0,\al,\D\setminus \al).
	\end{equation}
As in part (a) of this proof and since $h(0)=0$, 	
\begin{equation}\label{Lemma2p10.7}		
\omega(0, \alpha,\D\setminus \al)\leq 	\omega(0, \beta,\Omega\setminus \beta),
\end{equation}	
	where this time $\beta=\{e^{-\mu s}h(\sigma):s\in[0,t]\}$. Consider the ``spiral-Koebe domain"
	$$
	\Omega^*=\mathbb{C}\setminus\{e^{-\mu s}h(\sigma):s\in(-\infty,t]\}
	$$
	and note that $\Omega\setminus \beta\subset \Omega^*$, while $\beta\subset\partial(\Omega\setminus\beta)\cap\partial\Omega^*$. So,
	\begin{equation}\label{Lemma2p11}
	\omega(0,\beta,\Omega\setminus\beta)\le\omega(0,\beta,\Omega^*).
	\end{equation}
	
\medskip

We will now estimate the diameter of $\beta$.	
 For the sake of simplicity, set $\mu=x+iy, x>0$. Since $\beta$ is a compact set, we may find $t\ge t_2>t_1\ge0$ so that
	\begin{eqnarray}\label{Lemma2p12}
		\text{diam}\,\beta&=&|h(\sigma)|\;|e^{-\mu t_1}-e^{-\mu t_2}|=|h(\sigma)|\;|e^{-xt_1}e^{-iyt_1}-e^{-xt_2}e^{-iyt_2}| \nonumber\\
		&=&|h(\sigma)|\;\sqrt{e^{-2xt_1}-2e^{-x(t_1+t_2)}\cos\left(y\left(t_1-t_2\right)\right)+e^{-2xt_2}} \\
		&\le&|h(\sigma)|\;\sqrt{\left(e^{-xt_1}-e^{-xt_2}\right)^2}+|h(\sigma)|\;\sqrt{2\left(1-\cos\left(y\left(t_1-t_2\right)\right)\right)} \nonumber\\
		&\le&|h(\sigma)|\;\left|e^{-xt_1}-e^{-xt_2}\right|+|h(\sigma)|\;\sqrt{\left[y\left(t_1-t_2\right)\right]^2}\nonumber\\
		&=&|h(\sigma)|\;(e^{-xt_1}-e^{-xt_2})+|h(\sigma)|\;|y|(t_2-t_1)\nonumber\\
		&\le&|h(\sigma)|\;(1-e^{-xt}+|y|t) \le |h(\sigma)|\;(x+|y|)t\le 2|h(\sigma)|\;|\mu| t. \nonumber
	\end{eqnarray}
	
	\medskip
	
	\begin{figure}
		\centering
		\includegraphics[scale=0.35]{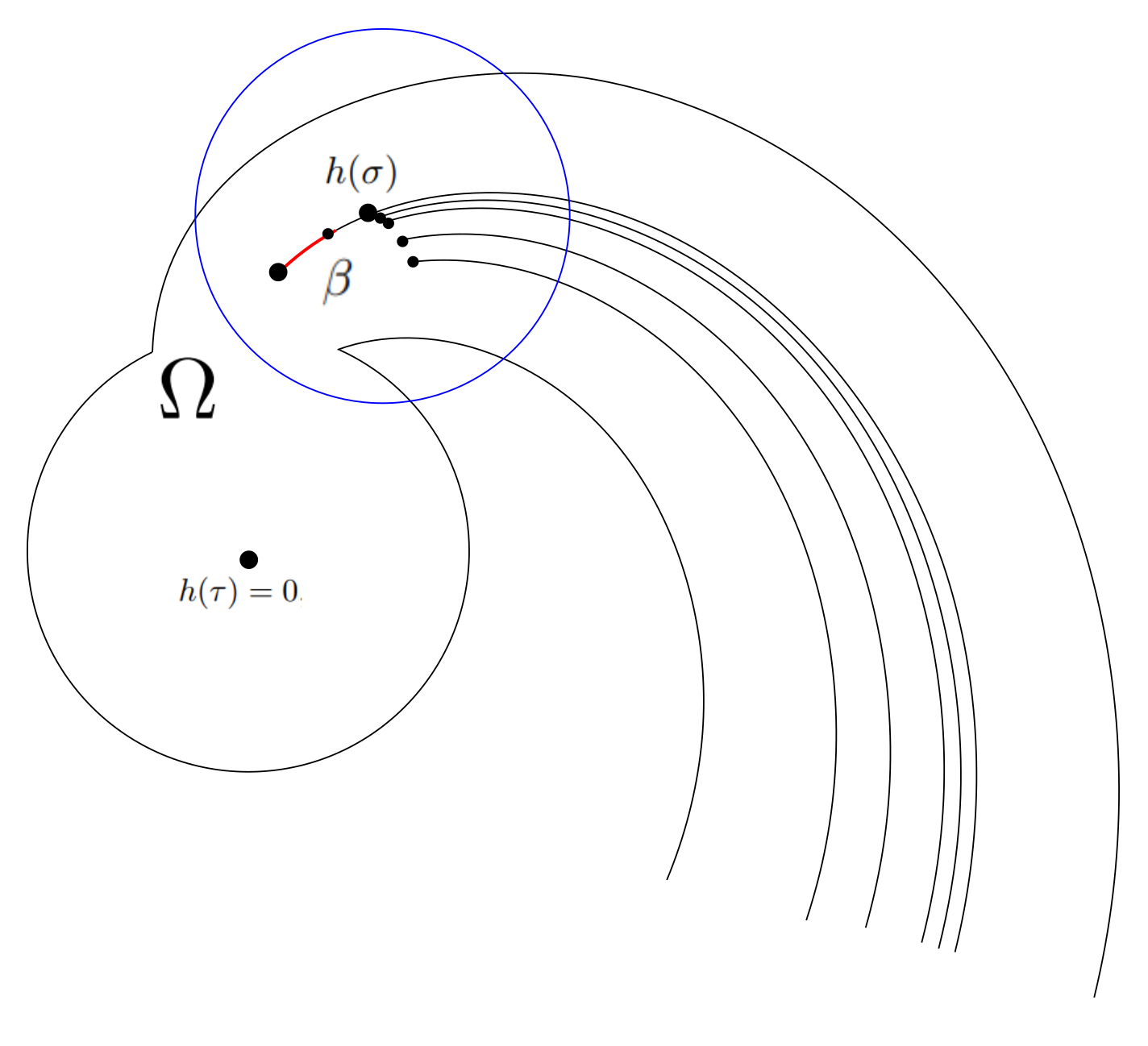}
		\caption{Elliptic case}
		\label{fig:elliptic initial}
	\end{figure}
	
	 Consider, first, the case that the initially fixed $t>0$ satisfies $t<\frac{2}{5|\mu|}$. Then the closure of the  disk $D\left(h(\sigma),2|\mu| |h(\sigma)|t\right)$ contains $\beta$, but not $0$ (see Figure \ref{fig:elliptic initial}). Through Lemma \ref{disk-lemma}, we find 
		\begin{equation}\label{Lemma2p13}
		\omega(0,\beta,\Omega^*)\le\frac{4}{\pi}\;\frac{\sqrt{2|\mu||h(\sigma)|}}{\sqrt{{\rm dist}\,(0,\partial \Omega^*)}}\;\sqrt{t}.
		\end{equation}
Combining (\ref{Lemma2p10})-(\ref{Lemma2p13}) and (\ref{hG elliptic}), we infer that 	
\begin{eqnarray}\label{Lemma2p14}
\text{diam}\left[\al(t,\sigma)\right]
&\le &	2\pi\;\frac{4}{\pi}\;\frac{\sqrt{2|\mu||h(\sigma)|}}{\sqrt{{\rm dist}\,(0,\partial \Omega^*)}}\;\sqrt{t} \\
&\le & 
8\frac{\sqrt{2|\mu||h(\sigma)|}}{\sqrt{|h(\sigma)|-{\rm diam}\,\beta}}\;\sqrt{t}    \nonumber \\
&	\le & 
8
\frac{\sqrt{2|\mu||h(\sigma)|}}
{\sqrt{|h(\sigma)|-|h(\sigma)|2|\mu|t}}\;\sqrt{t} 
\nonumber \\
&\le &
8\sqrt{10}\;\sqrt{|\mu|}\;\sqrt{t}  \nonumber \\
&=&
8\sqrt{10}\;\sqrt{|G'(0)|}\;\sqrt{t}. \nonumber
\end{eqnarray}

	For $t\ge\frac{2}{5|\mu|}$, we have
	\begin{eqnarray}
\text{diam}\left[\alpha(t,\sigma)\right]	
&\le&
2=\sqrt{10|\mu|}\;\sqrt{\frac{2}{5|\mu|}}\le \sqrt{10|\mu|}\;\sqrt{t} 
\\
&\leq &
8\sqrt{10}\;\sqrt{|G'(0)|}\;\sqrt{t}. \nonumber
	\end{eqnarray}
	
	\medskip

Finally, assume that $\tau\in\D\setminus\{0\}$. Set
$$
\psi(\zeta)=\frac{\tau-\zeta}{1-\bar{\tau}\zeta}
$$ and note that $\psi$ is a conformal mapping of $\D$ onto $\D$ with $\psi^{-1}=\psi$. Consider the semigroup $\tilde\phi_s=\psi\circ\phi_s\circ \psi,\;\;s\ge 0$,
which is elliptic with Denjoy-Wolff point $\tilde{\tau}=0$. Let $\tilde{G}:\D\to\C$ be the infinitesimal generator of $(\tilde\phi_s)$. Observe that for every $s\geq 0$, $\tilde{\phi}_s^\prime(0)=\phi_s^\prime(\tau)$. This implies that the semigroups $(\phi_s)$ and $(\tilde{\phi_s})$ have the same spectral value and hence 	$\tilde{G}^\prime(0)=G^\prime(\tau)$; see Subsection 
\ref{2.2}.  Set 
$$
\tilde{\alpha}(t,\sigma)=\{\tilde{\phi}_s(\sigma):s\in [0,t]\}.
$$	
By what we have already proved, since $\tilde{\tau}=0$, we have for $\zeta_0\in\partial\mathbb{D}$,
\begin{equation}\label{L2p22}
\text{diam}[\tilde{\alpha}(t,\zeta_o)]\leq 8\sqrt{10}\;\sqrt{|\tilde{G}'(0)|}\;\sqrt{t}=
8\sqrt{10}\;\sqrt{|G'(\tau)|}\;\sqrt{t}.
\end{equation}

\medskip

For $\sigma\in\partial\D$, set
$$
\zeta_o=\psi(\sigma)=\frac{\tau-\sigma}{1-\bar{\tau}\sigma}\in\partial \D, \;\;\;\sigma\in\partial \D,
$$ 
and let $0\leq s_1\leq s_2\leq t$ be such that
$$
\text{diam}[\alpha(t,\sigma)]=|\phi_{s_1}(\sigma)-\phi_{s_2}(\sigma)|.
$$ 
Then
\begin{eqnarray}\label{L2p20}
\text{diam}[\alpha(t,\sigma)]&=& |\phi_{s_1}(\sigma)-\phi_{s_2}(\sigma)| \\
&=& 
\left |\phi_{s_1}\left (\psi\left (\frac{\tau-\sigma}{1-\bar{\tau}\sigma}\right )\right )-
\phi_{s_2}\left (\psi\left (\frac{\tau-\sigma}{1-\bar{\tau}\sigma}\right )\right )\right | \nonumber \\
&=&
|\psi(\tilde{\phi}_{s_1}(\zeta_o))-\psi(\tilde{\phi}_{s_2}(\zeta_o))|
\nonumber \\
&=&
\left |\frac{\tau-\tilde{\phi}_{s_1}(\zeta_o)}{1-\bar{\tau}\tilde{\phi}_{s_1}(\zeta_o)}-
\frac{\tau-\tilde{\phi}_{s_2}(\zeta_o)}{1-\bar{\tau}\tilde{\phi}_{s_2}(\zeta_o)}
\right | 
\nonumber \\
&=&
\frac{(1-|\tau|^2)\;|\tilde{\phi}_{s_1}(\zeta_o)-\tilde{\phi}_{s_2}(\zeta_o)|}{|1-\bar{\tau}\tilde{\phi}_{s_2}(\zeta_o)|\;\,|1-\bar{\tau}\tilde{\phi}_{s_1}(\zeta_o)|}
\nonumber \\
&\leq &
\frac{(1+|\tau|)\;|\tilde{\phi}_{s_1}(\zeta_o)-\tilde{\phi}_{s_2}(\zeta_o)|}{1-|\tau|}.
\nonumber
\end{eqnarray}
Therefore,
\begin{equation}\label{L2p21}
\text{diam}[\alpha(t,\sigma)]\leq \frac{2\;|\tilde{\phi}_{s_1}(\zeta_o)-\tilde{\phi}_{s_2}(\zeta_o)|}{1-|\tau|}\leq \frac{2\;\text{diam}[\tilde{\alpha}(t,\zeta_o)]}{1-|\tau|}.
\end{equation}

It follows from (\ref{L2p22}) and (\ref{L2p21}) that
\begin{equation}\label{L2p23}
\text{diam}[\alpha(t,\sigma)]\leq \frac{16\sqrt{10}}{1-|\tau|}\;\sqrt{|G'(\tau)|}\;\sqrt{t}.
\end{equation}
\end{proof}

Combining these last two lemmas, we are finally ready to prove Theorem \ref{T3}. We restate it here.

\begin{theo}\label{T3p}
	{\rm (a)} Let $(\phi_t)$ be a non-elliptic semigroup in $\D$ with infinitesimal generator $G$. For every $t\ge0$ and every $z\in	\overline{\D}$,
	\begin{equation}\label{T3e1p}
	|\gamma_z(t)-z|\leq 16 \sqrt{|G(0)|}\;\sqrt{t}.
	\end{equation} 
	{\rm (b)}
	Let $(\phi_t)$ be an elliptic semigroup in $\D$ with infinitesimal generator $G$ and Denjoy-Wolff point $\tau$. For every $t\ge0$ and every $z\in	\overline{\D}$,
	\begin{equation}\label{T3e2p}
	|\gamma_z(t)-z|\le \frac{16\sqrt{10}}{1-|\tau|}\;\sqrt{|G'(\tau)|}\;\sqrt{t}.
	\end{equation} 
\end{theo}

\begin{proof}
	(a) Suppose that $(\phi_t)$ is non-elliptic with Koenigs function $h$. Let $z\in\partial\mathbb{D}$. If $h(z)=\infty$, then $z$ is a boundary fixed point of the semigroup and $\phi_t(z)=z$, for all $t\ge0$. Therefore $|\gamma_z(t)-z|=0$, for all $t\ge0$, and the outcome is trivial. If $h(z)\in\mathbb{C}$ (which happens for nearly every $z\in\partial\mathbb{D}$, in terms of angular limits), then by Lemma \ref{Lemma2},
	 $$
	 |\gamma_z(t)-z|=|\gamma_z(t)-\gamma_z(0)|\le\text{diam}\left[\al(t,z)\right]\le 16 \sqrt{|G(0)|}\;\sqrt{t},
	 $$ 
	 for all $t\ge0$ and we again have the desired outcome. Finally, fix $t\ge0$ and consider the subharmonic function $u(z)=|\phi_t(z)-z|=|\gamma_z(t)-z|$, $z\in\mathbb{D}$. Through a combination of Lemmas \ref{Lemma1} and \ref{Lemma2} we find
	$$
	\limsup\limits_{z\to \zeta}u(z)\le\text{diam}\left[\al(t,\zeta)\right]\le 16 \sqrt{|G(0)|}\;\sqrt{t},
	$$
	for nearly every $\zeta\in\partial\mathbb{D}$. By the maximum principle for subharmonic functions,
	$$
	u(z)=|\gamma_z(t)-z|\le 16 \sqrt{|G(0)|}\;\sqrt{t},
	$$
	and the desired result is proved for $z\in\mathbb{D}$, as well.
	
	(b) If $(\phi_t)$ is elliptic, an identical proof through the use of Lemmas \ref{Lemma1} and \ref{Lemma2} implies the desired result.
\end{proof}


\section{{\bf Final remarks}}

\begin{rmk}\label{R1} Suppose that $(\phi_t)$ is a semigroup in $\mathbb D$. If $f$ maps  $\mathbb D$ 
conformally onto a simply connected domain $D$, then one can define
\begin{equation}\label{i1}
\phi_t^f:=f\circ\phi_t\circ f^{-1}:D\to D
\end{equation} 
and easily verify that $(\phi_t^f)_{t\geq 0}$ is a semigroup in $D$. It may be called a $D$-version of  $(\phi_t)$. The conformally invariant properties of a semigroup  $(\phi_t)$ (that is, those that are shared by all versions of  $(\phi_t)$) are of particular interest.

Theorems \ref{T1} and \ref{T2} present such conformally invariant properties.
On the other hand, it is remarked in \cite{CGR} that for semigroups in a half-plane, in general, we cannot have a bound for the initial speed. So, Theorem \ref{T3} does not give a conformally invariant property.  
\end{rmk}

\medskip

\begin{rmk}\label{T1Rem}
	The Euclidean curvature of a spiral curve around the origin becomes unbounded as we approach the origin (unless the spiral curve reduces to a half-line). Because of (\ref{relation}) and (\ref{osgoodI}), the same is true for the hyperbolic curvature in $\Omega$. Thus the dependence on $|z-\tau|$ of the upper bound 
	in Theorem \ref{T1}(b) is necessary and natural. By the same reason, we cannot have a bound for the hyperbolic curvature of {\it forward} orbits in the elliptic case (again, unless the orbits are rectilinear segments). 
\end{rmk}

\medskip

\begin{rmk}\label{T3Rem}
Theorem \ref{T3} provides bounds for the quantity $|\gamma_z(t)-z|$, $z\in\overline{\D}$, $t\geq 0$. The proof, however, shows that the same bounds hold for the larger quantity ${\rm diam}\,[\al(t,z)]$, where $\al(t,z)=\{\gamma_z(s):s\in [0,t]\}$.	This, seemingly stronger, result is in fact equivalent to the above. Indeed, let $0\le t_1<t_2\le t$ be such that ${\rm diam}\,[\al(t,z)]=|\gamma_z(t_2)-\gamma_z(t_1)|$. Then
\begin{eqnarray*}
{\rm diam}\,[\al(t,z)]&=&|\gamma_z(t_2)-\gamma_z(t_1)|=|\phi_{t_2}(z)-\phi_{t_1}(z)|\\
&=&|\phi_{t_2-t_1}(\phi_{t_1}(z))-\phi_{t_1}(z)| 
=
|\gamma_\zeta(u)-\zeta|,
\end{eqnarray*}
where $\zeta=\phi_{t_1}(z)$ and $u=t_2-t_1\leq t$.

\end{rmk}

\medskip

\begin{rmk}\label{T3Rem2}
Recall that in Theorem \ref{T3} we obtained  the bound
\begin{equation}\label{T3Rp1}
	|\gamma_z(t)-z|=|\phi_t(z)-z|\le \frac{16\sqrt{10}}{1-|\tau|}\;\sqrt{|G'(\tau)|}\;\sqrt{t},\;\;\;\;\;t\geq 0,\;z\in\overline{\D},
\end{equation}
for every elliptic semigroup with Denjoy-Wolff point $\tau$. 
We present an example that shows that the term $(1-|\tau|)^{-1}$ cannot be omitted in the right hand side.

Fix $\tau\in (-1,0)$ and consider the function
\begin{equation}\label{T3Rp2}
h(z)=\left (\frac{\tau+1}{\tau-1}\right )^2\,\left (\frac{z-1}{z+1}\right )^2-1
\end{equation}
which maps $\D$ conformally onto the starlike domain $\Omega=\C\setminus (-\infty,-1]$ with $h(\tau)=0$ and $h(1)=-1$. The inverse function is given by
\begin{equation}\label{T3Rp3}
h^{-1}(w)=\frac{(\tau+1)+(\tau-1)\sqrt{w+1}}{(\tau+1)-(\tau-1)\sqrt{w+1}}
\end{equation}
with the principal branch of the square roots. The semigroup $\phi_t(z)=h^{-1}(e^{-t}h(z))$, $t\geq 0,\;z\in \D$, is elliptic with 
Denjoy-Wolff point $\tau$. The forward orbit starting from the point $1$ is traced along the line segment $(\tau,1]$. Its initial speed can be computed using 
(\ref{T3Rp2}), (\ref{T3Rp3}); we easily find that
\begin{equation}\label{T3Rp4}
|\phi_t(1)-1|=\left |\frac{2(\tau-1)\sqrt{1-e^{-t}}}{(\tau+1)-(\tau-1)\sqrt{1-e^{-t}}}\right |.
\end{equation}
Therefore,
\begin{equation}\label{T3Rp5}
\lim_{t\to 0}\frac{|\phi_t(1)-1|}{\sqrt{t}}= \left |\frac{2(\tau-1)}{\tau+1}\right |\geq \left |\frac{2}{\tau+1}\right |=
\frac{2}{1-|\tau|}.
\end{equation}
\end{rmk}

\medskip

\begin{rmk}\label{T3Rem3}
Let $(\phi_t)$ be a non-elliptic semigroup in $\D$ with infinitesimal generator $G$ and Koenigs function $h$. Theorem \ref{T3} (a) asserts that for every $t\ge0$ and every $z\in	\overline{\D}$,
\begin{equation}\label{T3R3p1}
|\phi_t(z)-z|\leq 16 \sqrt{|G(0)|}\;\sqrt{t}.
\end{equation} 
We explain here why the term $\sqrt{|G(0)|}$ is necessary in the right hand side.
Fix $r>0$ and consider the semigroup $\tilde\phi_t(z)=\phi_{rt}(z)$. The infinitesimal generator $\tilde G$ and the Koenigs function $\tilde h$ of $(\tilde\phi_t)$ are given by $\tilde G=r G$ and $\tilde h=h/r$. Moreover, 
for every $t\ge0$ and every $z\in	\overline{\D}$,
\begin{equation}\label{T3R3p2}
|\tilde\phi_t(z)-z|=|\phi_{rt}(z)-z|\leq 16\sqrt{G(0)}\sqrt{r}\sqrt{t}=16\sqrt{\tilde G(0)}\sqrt{t}.
\end{equation} 
Therefore, we cannot remove the term $\sqrt{|G(0)|}$  from (\ref{T3R3p1}). In addition, (\ref{T3R3p2}) shows that the bound is invariant under this ``time change" of the semigroup.

A similar remark applies for the term $\sqrt{|G'(\tau)|}$ in (\ref{T3Rp1}).
\end{rmk}






\begin{thebibliography}{99}
	
	
		\bibitem{Aba} M. Abate, {\sl Holomorphic Dynamics on Hyperbolic Riemann Surfaces}.
	De Gruyter, 2023.
	
	
	
	
	\bibitem{berkson} E. Berkson, H. Porta,\, {\sl Semigroups of analytic functions and composition operators}, Michigan Math. J. 25 (1978), 101-115.
	
	\bibitem {Bet1} D. Betsakos, \, {\sl On the asymptotic behavior
		of the trajectories of semigroups of holomorphic functions}, J. Geom. Anal. 26 (2016), 557-569.

	
	

\bibitem{BCZ} D. Betsakos, F. J. Cruz-Zamorano,   K. Zarvalis, {\sl On the rates of convergence of orbits in semigroups of holomorphic functions}, Ann. Sc. Norm. Super. Pisa Cl. Sci. (5) (to appear). 


	
	\bibitem{BK} D. Betsakos, N. Karamanlis, \,{\sl On the monotonicity of the speeds for semigroups of holomorphic self-maps of the unit disc}, Trans. Amer. Math. Soc. 377 (2024), 1299-1319.
	
	
	\bibitem{BZ} D. Betsakos,  K. Zarvalis, {\sl Semigroups of holomorphic functions; rectifiability and Lipschitz properties of the orbits}, Canadian J. Math. (to appear). 
	
	
	\bibitem{book} F. Bracci, M. D. Contreras,  S. D\'{i}az-Madrigal, \textit{Continuous Semigroups of Holomorphic Functions in the Unit Disc}. Springer, 2020.
	
	
	\bibitem{BCDG2} F. Bracci, M. D. Contreras, S. D\'{i}az-Madrigal, H. Gaussier,\,
	{\sl Non-tangential limits and the slope of trajectories of holomorphic semigroups of the unit disc},
	Trans. Am. Math. Soc. 373 (2020), 939-969.
	
	\bibitem{asympt} F. Bracci, M. D. Contreras, S. D\'{i}az-Madrigal, H. Gaussier, and A. Zimmer, \,{\sl Asymptotic behavior of orbits of holomorphic semigroups}, J. Math. Pures Appl. 133 (2020), 263-286.
	
	
	
	
\bibitem{BCK} F. Bracci, D. Cordella, M. Kourou, \,{\sl  Asymptotic monotonicity of the orthogonal speed and rate of convergence for semigroups of holomorphic self-maps of the unit disc},
Rev. Mat. Iberoam. 38 (2022), 527-546.	
	
\bibitem{CZ}	A. Christodoulou, K. Zarvalis, {\sl Semigroup models for discrete holomorphic iteration in the unit disc}, Adv. Math. 503 (2026), Paper No. 111203, 51 pp.
	
	\bibitem{CL} 
E. F. 	Collingwood, A. J.  Lohwater,\,
	{\sl The Theory of Cluster Sets. }
	 Cambridge University Press, 1966.
	
	
	
	
		\bibitem{CDG} M.D. Contreras, S. Diaz-Madrigal, P. Gumenyuk,\,
	{\sl Slope problem for trajectories of holomorphic semigroups in
		the unit disk}, Comput. Methods Funct. Theory 15 (2015),  117-124.
	
	\bibitem{CDP} M. D. Contreras, S. D\'{i}az-Madrigal,  C. Pommerenke,\,
	{\sl Fixed points and boundary behaviour of the Koenigs function},
		Ann. Acad. Sci. Fenn. Math. 29 (2004),  471-488.
	
	

	
	\bibitem{CGR}  M. D. Contreras, C. Gómez-Cabello, L. Rodr\'iguez-Piazza,\,{\sl On the uniform convergence of continuous semigroups},  Constr. Approx. (to appear).
	
	\bibitem{gromov} M. Coornaert, T. Delzant,  A. Papadopoulos, \textit{G\'{e}om\'{e}trie et Th\'{e}orie des Groupes, Les Groupes Hyperboliques de Gromov}. Lecture Notes Math. 1441, Springer, Berlin, 1990. 
	
	
	
	
	\bibitem{GF} J. L. Fern\'andez, A. Granados \,{\sl On geodesic curvature and conformal mapping}, Algebra i Analiz, 9:3 (1997), 220–244; St. Petersburg Math. J., 9:3 (1998), 615–637.
	
	\bibitem{FRW} C. H. FitzgGerald, B. Rodin, S. E. Warschawski, \,{\sl Estimates of the harmonic measure of a continuum in the unit disk}, Trans. Amer. Math. Soc. 287 (1985), 681-685.
	
	\bibitem{Garnett} J. B. Garnett, D. E. Marshall, \textit{Harmonic Measure}. Cambridge University Press, 2005.
	
	
	
	\bibitem{Gum} P. Gumenyuk,\, {\sl Angular and unrestricted limits of one-parameter semigroups in the unit disk},
		J. Math. Anal. Appl. 417 (2014),  200-224.
	
	
	\bibitem{Kel} G. Kelgiannis, {\sl Trajectories of semigroups of holomorphic functions and harmonic measure}, 
		J. Math. Anal. Appl. 474 (2019), 1364-1374.
	
	\bibitem{curv} D. Minda,\,{\sl Applications of hyperbolic convexity to Euclidean and spherical convexity}, J. Analyse Math. 49 (1987), 90-105.
	
	\bibitem{M} D. Minda,\,{\sl A reflection principle for the hyperbolic metric and applications to geometric function theory}, 
		Complex Variables Theory Appl. 8 (1987),  129-144.
	
	
	\bibitem{osgood} B. Osgood, {\sl Some properties of $f''/f'$ and the Poincar\'{e} metric}, Indiana Univ. Math. J. 31 (1982), 449-461.
	
	\bibitem{Per}  L. Perko, \,
	{\sl Differential Equations and Dynamical Systems.}
	Third edition,
	Springer-Verlag, 2001.
	
	\bibitem{pomm} C. Pommerenke, \textit{Univalent Functions: With a Chapter on Quadratic Differentials by Gerd Jensen}. Vanderhoeck \& Ruprecht, 1975.
	
	
	

	\bibitem{Solynin} A. Yu. Solynin, \,{\sl On the harmonic measure of continua of a fixed diameter} (in Russian), Zap. Nauchn. Sem. LOMI 144 (1985), 146-148.
	
	\bibitem{illinois} K. Zarvalis, \,{\sl Quasi-geodesics and backward orbits under semigroups of holomorphic functions}, Illinois J. Math. 67 (2023), 185-202.
\end{thebibliography}
\end{document}